\documentclass[11pt]{article}

\usepackage[letterpaper,margin=1in]{geometry}
\usepackage[T1]{fontenc}
\usepackage[utf8]{inputenc}
\usepackage{lmodern}
\usepackage{microtype}
\usepackage{amsmath,amssymb,amsthm,mathtools,bm}
\usepackage{booktabs,tabularx,array}
\usepackage{enumitem}
\usepackage{algorithm}
\usepackage{algpseudocode}
\algrenewcommand\algorithmicrequire{\textbf{Input:}}
\algrenewcommand\algorithmicensure{\textbf{Output:}}
\usepackage{xcolor}
\usepackage{graphicx}
\usepackage{hyperref}
\makeatletter
\providecommand{\theHALG@line}{}
\renewcommand{\theHALG@line}{\thealgorithm.\arabic{ALG@line}}
\makeatother
\usepackage[nameinlink,noabbrev]{cleveref}
\usepackage[backend=biber,style=authoryear,sorting=nyt,maxcitenames=2,maxbibnames=9,useprefix=true]{biblatex}
\hypersetup{colorlinks=true,linkcolor=blue!40!black,citecolor=blue!40!black,urlcolor=blue!40!black}
\allowdisplaybreaks[1]
\setlist{itemsep=0.2em,topsep=0.3em}
\numberwithin{equation}{section}

\newtheorem{theorem}{Theorem}[section]

\theoremstyle{definition}

\theoremstyle{remark}

\newcommand{\RR}{\mathbb{R}}
\newcommand{\EE}{\mathbb{E}}
\newcommand{\PP}{\mathbb{P}}
\newcommand{\tr}{\operatorname{tr}}
\newcommand{\diag}{\operatorname{diag}}
\newcommand{\dvec}{\operatorname{diagv}}
\newcommand{\rhoE}{\boldsymbol\rho}
\newcommand{\one}{\mathbf{1}}
\newcommand{\ellv}{\boldsymbol{\ell}}
\newcommand{\rv}{\boldsymbol{r}}
\newcommand{\bv}{\boldsymbol{b}}
\newcommand{\TV}{\mathsf{T}}
\newcommand{\Cov}{\operatorname{Cov}}

\title{OD-Aware Rank-One Updates of a Kirchhoff Index on Metrized Graphs}
\author{Yifei Sun\thanks{\texttt{yifeisun@umich.edu}}}
\date{}

\begin{document}
\maketitle

\begin{abstract}
We propose an OD-aware edge-importance metric that measures the change
in a continuous Kirchhoff index under road interventions. Roads are
represented as intervals of a metrized graph, allowing trip endpoints
to lie along their interiors. Starting from the pointwise resistance
kernel, we derive finite Laplacian representations for uniform-arclength
and origin--destination (OD)-weighted evaluation, including the
within-road contributions. The OD-weighted index recovers the uniform
case for length-proportional independent demand. We then combine these
representations with rank-one updates to evaluate partial conductance
reduction, deletion, and insertion. A retention rule $g(\theta)=\theta^p$,
with $p>1$, adjusts sampling and access probabilities so that partial
reduction converges to the specified deletion state when the surviving
network is connected and backup access is feasible. Spatial projection
and exact edge subdivision connect the continuous indices to road data.
A greedy procedure uses shared randomized responses for screening and
full-score evaluation before accepting an intervention. The analysis
applies to finite, connected, undirected, linear resistance networks.
\end{abstract}


\section{Introduction}\label{sec:intro}

The Kirchhoff index provides a global measure of network connectivity
by aggregating effective resistance over vertex pairs
\parencite{KleinRandic1993,GutmanMohar1996}. Its change under an edge
intervention quantifies the effect on the network as a whole. We extend this approach to road networks with continuous
locations and heterogeneous origin--destination (OD) demand. Our
edge-importance metric accounts for the physical positions at which
trips enter and leave the network, as well as changes in those positions
when a road is degraded or removed.

A road network contains information that a vertex-uniform evaluation
does not capture. Trip endpoints can occur inside road segments, and
adding degree-two vertices for geometric or computational purposes can
change an equally weighted vertex index. OD demand is also distributed
unevenly across the network. Moreover, a road may serve both as a
connection between junctions and as an access location for nearby
origins or destinations. Reducing its conductance therefore affects the
network response and the accessibility of locations on that road.
Comparing interventions requires a specified sampling measure and a
consistent treatment of demand after the intervention.

Several components of this problem have been studied separately.
Traffic-weighted resistance has been used to evaluate communication
networks \parencite{TizghadamLeonGarcia2010}, and Kirchhoff-based
reconfiguration and $\theta$-controlled edge centrality have been
investigated on finite graphs \parencite{HackettEtAl2013,LiZhang2018}.
Potential theory on metrized graphs provides resistance kernels for
points in edge interiors \parencite{BakerRumely2007,Cinkir2014}.
We build on these results to evaluate interventions when continuous
road geometry, OD weights, and access locations are specified jointly.
The pointwise resistance kernel and the rank-one inverse identity are
used as existing mathematical tools.

We first derive a finite representation of the Kirchhoff-type index
obtained by independently sampling two locations uniformly along the
physical road arclength. This continuous index, denoted V2, extends the
vertex-based reference V1 while preserving the physical sampling measure
under subdivision. We then derive V3 for a general joint distribution
over origin and destination road intervals. V3 reduces exactly to V2
when the road-pair probabilities are proportional to the product of
road lengths. We also distinguish this conditionally uniform interval
model from demand concentrated at accurately projected access points.
These representations provide the network objectives on which the
intervention scores are based.

For each objective, we evaluate the global change caused by modifying
a road's conductance. The resulting scores combine the rank-one
response with changes in continuous sampling, OD access, and within-road
resistance. We use $g(\theta)=\theta^p$, $p>1$, to reduce the sampling
or access probability retained on a degrading road. Under connectivity
and feasible-backup assumptions, the score converges to that of the
specified complete deletion. Finally, we formulate spatial projection,
exact graph refinement, and current-state greedy editing, with shared
randomized responses used to screen candidates before their full scores
are evaluated. The analysis establishes the index representations,
intervention identities, and closure limit; city-scale performance and
transportation-service improvements require empirical evaluation.

\section{Related Work}\label{sec:related}

\paragraph{Kirchhoff Index.}
\textcite{KleinRandic1993} introduced resistance distance, and
\textcite{GutmanMohar1996} established the equivalence of the
Kirchhoff and quasi-Wiener indices. For a connected, undirected,
weighted graph with $n$ vertices and Laplacian $L$, the classical
Kirchhoff index satisfies
\begin{equation}\label{eq:classical-kirchhoff}
\operatorname{Kf}(G)=n\,\tr(L^\dagger).
\end{equation}
\textcite{GhoshBoydSaberi2008} studied the allocation of conductance to
minimize total effective resistance. \textcite{TizghadamLeonGarcia2010}
incorporated nonuniform traffic through traffic-aware betweenness and
network criticality, relating the latter to demand-weighted end-to-end
resistance in communication networks. Our vertex reference is
$K_1=\tr(L^\dagger)$; the continuous indices additionally specify the
positions associated with demand along each road. Transportation
assignment models account for travel costs and route choice
\parencite{BeckmannEtAl1956}, and \textcite{CianfanelliEtAl2023} related
single-link interventions to resistance under particular equilibrium
assumptions. The present work uses linear, undirected resistance as a
network-evaluation metric and does not model congestion or equilibrium
route choice.

\paragraph{Rank-One Updates.}
Changing one edge's conductance produces a rank-one perturbation of
the graph Laplacian. \textcite{HackettEtAl2013} used Kirchhoff-index
optimization to reconfigure application-dependent communication
networks. \textcite{LiZhang2018} defined $\theta$-Kirchhoff edge
centrality through the increase in the vertex Kirchhoff index when an
edge retains a fraction $\theta$ of its conductance, and developed
nearly linear-time approximation algorithms for all-edge evaluation
in the setting $0<\theta\le1/2$. \textcite{PredariEtAl2023} studied
greedy edge insertion for resistance-based graph robustness. We adopt
the same global intervention perspective and use the rank-one identity
to evaluate continuous and OD-weighted objectives. The complete
intervention score also includes the change in within-road resistance
and in the sampling or access distribution, both of which matter when
an edge carrying trip endpoints approaches closure.

\paragraph{Metrized Graphs.}
Metrized graphs represent edges as continuous intervals.
\textcite{BakerFaber2006} described their Laplacians, potential kernels,
and electrical-network interpretation, while
\textcite{BakerRumely2007} developed the associated harmonic analysis
and continuous Green operators. \textcite{Cinkir2011} expressed the
tau constant using a finite discrete Laplacian and its pseudoinverse,
and \textcite{Cinkir2014} obtained explicit piecewise
Arakelov--Green expressions for positions on graph edges.
\textcite{AnderesEtAl2020} studied resistance metrics and covariance
functions on graphs with Euclidean edges; \textcite{deJongShokrieh2022}
derived cross-ratio identities and Rayleigh laws for metric graphs.
Using the pointwise resistance kernel from this literature, we integrate
against physical-arclength and road-pair OD measures to obtain finite
matrix expressions for the intervention objectives. The integration
retains the contribution of pairs on the same edge. The resulting
mean-resistance index differs from the tau constant, as illustrated in
\Cref{app:sketch}.

\paragraph{Computation.}
Fast Kirchhoff-centrality evaluation and resistance-based graph
augmentation have been studied by \textcite{LiZhang2018} and
\textcite{PredariEtAl2023}. \textcite{KalmanKrauthgamer2021} placed
electrical resistance within a broader family of flow metrics that
also connects shortest paths and cuts. Randomized matrix evaluation
provides another relevant set of tools: \textcite{AvronToledo2011}
analyzed stochastic trace estimators, and \textcite{MeyerEtAl2021}
developed Hutch++. Our computation uses shared randomized Laplacian
responses to screen many interventions, followed by evaluation of the
complete scores for selected candidates. Because OD access can change
with an intervention, the random source vectors and their second
moments must be updated together with the Laplacian. Random probing,
low-rank updates, and greedy selection are established techniques;
the algorithm below specifies how they are used with the continuous,
state-dependent objectives considered here.

\section{OD-Aware Kirchhoff Index on Metrized Graphs}\label{sec:setup}\label{sec:hierarchy}

We evaluate resistance under a specified distribution of locations on
the road network. The vertex, uniform-arclength, and OD-weighted
indices correspond to different choices of that distribution.

Let $G=(V,E)$ be a connected undirected multigraph with $n$ vertices,
$m$ non-loop edges, oriented incidence matrix $B=[b_e]$ (only for
algebra), and unsigned incidence matrix $U=|B|$. Each edge has
physical length $\ell_e>0$, full-edge resistance $r_e>0$, and constant
resistance density $r_e/\ell_e$ along its interval. Write
$\ellv=(\ell_e)\in\RR^m$ and $\rv=(r_e)\in\RR^m$.
Here $\diag(v)$ forms a diagonal matrix, $\dvec(A)$ extracts its
main diagonal as a vector.
The all-ones vector $\one$ has the dimension required by each product.
\begin{equation}\label{eq:laplacian}
L=B\diag(\rv)^{-1}B^\TV,\qquad D=\one^\TV\ellv,
\qquad \rhoE=\dvec(B^\TV L^\dagger B),\quad R_e=\rho_e.
\end{equation}
For vertices $i,j$, define the scalar pairwise effective resistance as
\begin{equation}\label{eq:vertex-R}
R_{ij}=(\boldsymbol e_i-\boldsymbol e_j)^\TV
L^\dagger(\boldsymbol e_i-\boldsymbol e_j),
\qquad d_L=\dvec(L^\dagger).
\end{equation}
The edge-endpoint resistance $R_e=R_{u_ev_e}$ is a scalar measured
through the entire network, whereas $r_e$ is the resistance of that
single edge alone. Thus $0<R_e\le r_e$; equality holds precisely when
$e$ is a bridge. The notation $R_{ij}$ similarly denotes a scalar
between arbitrary vertices, and $R_\Gamma(x,y)$ denotes the resistance
between two continuous positions.
Let $\Gamma$ be the associated metrized graph, $x_e(t)$ the point at
relative arclength $t\in[0,1]$ on edge $e=(u_e,v_e)$, and
\begin{equation}\label{eq:h}
h_e(t)=(1-t)\boldsymbol e_{u_e}+t\boldsymbol e_{v_e}.
\end{equation}
For two positions on distinct edges, the exact resistance is
\begin{equation}\label{eq:kernel-diff}
\begin{aligned}
R_\Gamma(x_e(t),x_f(s))
={}&(h_e(t)-h_f(s))^\TV L^\dagger(h_e(t)-h_f(s))\\
&+r_et(1-t)+r_fs(1-s),\qquad e\ne f.
\end{aligned}
\end{equation}
For two points on the \emph{same} edge, writing $d=|t-s|$ gives
\begin{equation}\label{eq:kernel-same}
R_\Gamma(x_e(t),x_e(s))
=R_ed^2+r_ed(1-d).
\end{equation}
The differing same-edge correction is essential for exact integration.
Writing $C_{\mathrm{in}}$ for the corresponding internal term, both
cases admit
\begin{equation}\label{eq:unified-kernel}
R_\Gamma(x,y)=(h_x-h_y)^\TV L^\dagger(h_x-h_y)
+C_{\mathrm{in}}(x,y).
\end{equation}
See \Cref{app:kernel} for the energy-based derivation.

\subsection{V1: vertex Kirchhoff index}
The finite-vertex baseline assigns equal weight to the original vertices:
\begin{equation}\label{eq:K1}
K_1=\tr(L^\dagger)=\operatorname{Kf}(G)/n.
\end{equation}
Assigning equal weights to newly inserted degree-two computational
vertices generally changes $K_1$.

\subsection{V2: continuous arclength Kirchhoff metric}
For independent $X,Y$ sampled uniformly along physical road length,
\begin{equation}\label{eq:K0-integral}
K_0=\frac{1}{D^2}\iint_{\Gamma\times\Gamma}
R_\Gamma(x,y)\,ds_x\,ds_y.
\end{equation}
\begin{theorem}[Finite form of the continuous index]\label{thm:H0}
Let $G$ be a finite, connected, undirected graph without self-loops
(parallel edges are permitted). Suppose every edge has positive physical
length $\ell_e$, positive resistance $r_e$, and constant resistance
density $r_e/\ell_e$ along its interval, with standard Kirchhoff
vertex conditions. If $X$ and $Y$ are independent and uniformly
distributed with respect to physical arclength on $\Gamma$, then
$K_0=\tr(L^\dagger H_0)+c_0$, where
\begin{align}
H_0&=\frac{\diag(U\ellv)}{D}
-\frac{(U\ellv)(U\ellv)^\TV}{2D^2}
-\frac{B\diag(\ellv)B^\TV}{3D},\label{eq:H0}\\
c_0&=\frac{\ellv^\TV\rv}{3D}
-\frac{\ellv^\TV\diag(\rv)\ellv}{6D^2}.\label{eq:c0}
\end{align}
Moreover, $H_0\succeq0$ and $H_0\one=0$.
\end{theorem}
The proof integrates the first two moments of $h_e(t)$ and handles
pairs on the same edge separately (\Cref{app:uniform}).
With $w=U\ellv/(2D)$ the relation to a vertex-weighted index is
\begin{equation}\label{eq:K0-vertex-correction}
K_0=2\tr[L^\dagger(\diag(w)-ww^\TV)]
+\frac{\ellv^\TV(\rv-\rhoE)}{3D}
-\frac{\ellv^\TV\diag(\rv)\ellv}{6D^2}.
\end{equation}
This representation evaluates the continuous arclength integral using
the finite vertex Laplacian. The length-induced vertex weights and
within-road terms distinguish it from the equally weighted V1 index.

\subsection{V3: continuous OD-weighted Kirchhoff metric}
Let $\Pi\in\RR_+^{m\times m}$ denote ordered road-pair OD probabilities,
$\one^\TV\Pi\one=1$. Conditional on the pair $(e,f)$, origin and
destination coordinates are independent uniform variables on their
respective road intervals. The joint OD matrix need not be symmetric.
The OD-weighted integral is
\begin{equation}\label{eq:KPi-integral}
K_\Pi=\EE_{(e,f)\sim\Pi}\!\left[
\int_0^1\int_0^1R_\Gamma(x_e(t),x_f(s))\,dt\,ds\right],
\quad z=(\Pi+\Pi^\TV)\one,\quad d_\Pi=\dvec(\Pi).
\end{equation}
\begin{theorem}[Finite form of the OD-weighted index]\label{thm:HPi}
Under the graph and resistance assumptions of \Cref{thm:H0}, let
$\Pi\ge0$ satisfy $\one^\TV\Pi\one=1$. Conditional on an ordered
road pair $(e,f)$ drawn with probability $\Pi_{ef}$, assume the two
road-interior coordinates are independent and uniformly distributed
on their respective intervals. Then
$K_\Pi=\tr(L^\dagger H_\Pi)+c_\Pi$, with
\begin{align}
H_\Pi&=\frac12\diag(Uz)
-\frac14U(\Pi+\Pi^\TV)U^\TV
-\frac16B\diag(z)B^\TV,\label{eq:HPi}\\
c_\Pi&=\frac16\rv^\TV(z-d_\Pi).\label{eq:cPi}
\end{align}
Then $H_\Pi\succeq0$, $H_\Pi\one=0$, and for
$\Pi=\ellv\ellv^\TV/D^2$ one has $K_\Pi=K_0$.
\end{theorem}
With endpoint-mean matrix $U/2$, the covariance derivation gives
\begin{equation}\label{eq:HPi-outer}
H_\Pi=\frac14U\big[\diag(z)-\Pi-\Pi^\TV\big]U^\TV
+\frac1{12}B\diag(z)B^\TV.
\end{equation}
The same-edge correction yields $c_\Pi$. In endpoint-resistance form,
\begin{equation}\label{eq:KPi-pair}
K_\Pi=\frac12 z^\TV U^\TV d_L
-\frac12\tr(\Pi^\TV U^\TV L^\dagger U)
+\frac16 z^\TV(\rv-\rhoE)-\frac16\rv^\TV d_\Pi.
\end{equation}
The full double-integral calculation appears in \Cref{app:odproof}.

For accurately projected OD positions with joint measure $\nu$,
replace uniform road-pair sampling by
$H_\nu=\EE_\nu[(h_X-h_Y)(h_X-h_Y)^\TV]$ and
$c_\nu=\EE_\nu[C_{\mathrm{in}}(X,Y)]$. The same identity
$K_\nu=\tr(L^\dagger H_\nu)+c_\nu$ then holds without the
conditional-uniform assumption.

The special choice $\Pi=\ellv\ellv^\TV/D^2$ recovers the V2
sampling law. Specifying a different joint measure changes the average
being evaluated; the associated intervention score must use that same
measure or an explicitly prescribed post-intervention access rule.

\section{Rank-One Edge-Importance Updates}\label{sec:intervention}

An edge-importance score is the change in the network index under a
specified intervention. We consider conductance reduction first, then
complete deletion and insertion with the corresponding post-edit
sampling and access distributions.

For an existing road $e$, let $\theta$ be the retained fraction of its
conductance, with $0<\theta\le1$:
\begin{equation}\label{eq:Ltheta}
c_e(\theta)=\frac{\theta}{r_e},\qquad r_e(\theta)=\frac{r_e}{\theta},\qquad
L_\theta=L-\frac{1-\theta}{r_e}b_eb_e^\TV.
\end{equation}
Sherman--Morrison on $\one^\perp$ gives the exact rank-one update
\begin{equation}\label{eq:rankone}
L_\theta^\dagger=L^\dagger+
\frac{(1-\theta)L^\dagger b_eb_e^\TV L^\dagger}{r_e-(1-\theta)R_e},
\qquad R_e=b_e^\TV L^\dagger b_e.
\end{equation}
For a fixed weighting matrix $H$, the corresponding trace change is
\begin{equation}\label{eq:fixed-trace-delta}
\tr(L_\theta^\dagger H)-\tr(L^\dagger H)
=\frac{(1-\theta)b_e^\TV L^\dagger H L^\dagger b_e}{r_e-(1-\theta)R_e}.
\end{equation}
The denominator is positive for $\theta>0$; the update also holds
at $\theta=0$ when the deleted edge is non-bridging.

\subsection{Adaptive sampling and access}
The fraction retained on the deteriorating road is
\begin{equation}\label{eq:g-power}
g(\theta)=\theta^p,\qquad p>1.
\end{equation}
For V2, this fraction multiplies the road's sampling weight. For V3,
it is the probability of retaining the normal road access instead of
using a feasible backup. The physical road's conductance still scales
by $\theta$, independently of this probability.

Define the actual road-weight vector and total sampling mass as
\begin{equation}\label{eq:adaptive-v2-data}
a(\theta)=\ellv-\ell_e(1-\theta^p)\boldsymbol e_e,
\qquad Z_\theta=\one^\TV a(\theta)=D-\ell_e+\ell_e\theta^p.
\end{equation}
Here $\boldsymbol e_e$ selects coordinate $e$ in $\RR^m$; it is not
the vertex-incidence vector $b_e\in\RR^n$. The matrix is
\begin{equation}\label{eq:H2-theta}
H_2(\theta)=\frac{\diag(Ua(\theta))}{D-\ell_e+\ell_e\theta^p}
-\frac{Ua(\theta)a(\theta)^\TV U^\TV}{2(D-\ell_e+\ell_e\theta^p)^2}
-\frac{B\diag(a(\theta))B^\TV}{3(D-\ell_e+\ell_e\theta^p)}.
\end{equation}
The complete V2 index, with the interior terms written out, is
\begin{equation}\label{eq:adaptive-K2}
\begin{aligned}
\widetilde K_2(\theta)
={}&\tr(L_\theta^\dagger H_2(\theta))
+\frac{\ellv^\TV\rv+\ell_e r_e(\theta^{p-1}-1)}{3(D-\ell_e+\ell_e\theta^p)}\\
&-\frac{\ellv^\TV\diag(\rv)\ellv+\ell_e^2r_e(\theta^{2p-1}-1)}
{6(D-\ell_e+\ell_e\theta^p)^2}.
\end{aligned}
\end{equation}

$W\ge0$ is the fixed area-to-area OD matrix with
$\one^\TV W\one=1$. The row-stochastic matrices
$T_N^{\mathrm{out/in}}$ and $T_B^{\mathrm{out/in}}$ give normal and
backup road access. They agree on unaffected rows, and the backup
maps have a zero column for the closing road. The full mapping is
\begin{align}
T_\theta^{\mathrm{out/in}}&=\theta^p T_N^{\mathrm{out/in}}+
(1-\theta^p)T_B^{\mathrm{out/in}},\label{eq:adaptive-v3-data}\\
\Pi(\theta)&=(T_\theta^{\mathrm{out}})^\TV W T_\theta^{\mathrm{in}},
\quad z(\theta)=[\Pi(\theta)+\Pi(\theta)^\TV]\one,
\quad \Pi=\Pi(1),\quad z=z(1).\label{eq:Pi-theta}
\end{align}
The matrices specify spatial access and road-pair OD probabilities. With the same
conditional-uniform road-interior sampling as in \Cref{thm:HPi},
\begin{equation}\label{eq:H3-dynamic}
H_{\Pi(\theta)}=\frac12\diag(Uz(\theta))
-\frac14U[\Pi(\theta)+\Pi(\theta)^\TV]U^\TV
-\frac16B\diag(z(\theta))B^\TV.
\end{equation}
Conditional independence of origin/destination access implies
$z_e(\theta)=\theta^p z_e$ and
$\Pi_{ee}(\theta)=\theta^{2p}\Pi_{ee}$. Consequently,
\begin{equation}\label{eq:adaptive-K3}
\begin{aligned}
\widetilde K_3(\theta)
={}&\tr(L_\theta^\dagger H_{\Pi(\theta)})
+\frac{(\rv-r_e\boldsymbol e_e)^\TV
[z(\theta)-\dvec(\Pi(\theta))]}{6}\\
&+\frac{r_e}{6}\left(\theta^{p-1}z_e-\theta^{2p-1}\Pi_{ee}\right).
\end{aligned}
\end{equation}
At $\theta=1$, these indices recover the V2 and V3 baselines.
\Cref{tab:three-models} displays their complete increases, with every
rank-one coefficient and every scalar correction expanded.
The detailed algebra is in \Cref{app:perturb}.

\subsection{Complete deletion and insertion}
Deletion uses surviving sampling/access locations; insertion requires
a specified policy for the new road. The signs are fixed by
\begin{equation}\label{eq:edit-signs}
\Delta^-_{e,v}=K_v(G-e)-K_v(G),\qquad
\Delta^+_{f,v}=K_v(G)-K_v(G+f).
\end{equation}
For deletion, $\Pi^-=(T_B^{\mathrm{out}})^\TV W T_B^{\mathrm{in}}$
has zero row and column $e$, and $z^-=(\Pi^-+(\Pi^-)^\TV)\one$.
V2 uses $a(0)=\ellv-\ell_e\boldsymbol e_e$ and total length $D-\ell_e$.
Thus $H_0^-=H_2(0)$, while $H_{\Pi^-}$ is obtained from
\eqref{eq:HPi} using $\Pi^-$. These zero-weight conventions keep the
same $n$ vertex coordinates without sampling the deleted interval.

An inserted road $f$ connects existing vertices. Define its actual
augmented road data by
\begin{equation}\label{eq:augmented-data}
B^+=[B\ b_f],\quad U^+=|B^+|,\quad
\ellv^+=\binom{\ellv}{\ell_f},\quad \rv^+=\binom{\rv}{r_f},\quad
R_f=b_f^\TV L^\dagger b_f.
\end{equation}
Choose row-stochastic insertion access maps $T_+^{\mathrm{out/in}}$
and set $\Pi^+=(T_+^{\mathrm{out}})^\TV W T_+^{\mathrm{in}}$ and
$z^+=[\Pi^++(\Pi^+)^\TV]\one$. The corresponding matrices are
\begin{equation}\label{eq:post-edit-H}
\begin{aligned}
H_0^+={}&\frac{\diag(U^+\ellv^+)}{D+\ell_f}
-\frac{U^+\ellv^+(\ellv^+)^\TV(U^+)^\TV}{2(D+\ell_f)^2}
-\frac{B^+\diag(\ellv^+)(B^+)^\TV}{3(D+\ell_f)},\\
H_{\Pi^+}={}&\frac12\diag(U^+z^+)
-\frac14U^+[\Pi^++(\Pi^+)^\TV](U^+)^\TV
-\frac16B^+\diag(z^+)(B^+)^\TV.
\end{aligned}
\end{equation}
\Cref{tab:add-delete} evaluates all six changes on these post-edit states.
V3 scores depend on the specified access policy.

With connected surviving roads, feasible backups, and $p>1$,
\Cref{tab:three-models} approaches the deletion scores in
\Cref{tab:add-delete} as $\theta\downarrow0$.
V1 retains its vertices; adaptive V2/V3 scores can have either sign.
Editing a subdivided physical road changes every descendant subedge
and generally requires a higher-rank update.
\clearpage
\setlength{\paperwidth}{11in}\setlength{\paperheight}{8.5in}
\pdfpagewidth=\paperwidth\pdfpageheight=\paperheight
\newgeometry{layoutwidth=11in,layoutheight=8.5in,left=0.38in,right=0.38in,top=0.35in,bottom=0.45in,footskip=0.23in}
\makeatletter\setlength{\@fptop}{0pt}\makeatother
\begin{table}[p]
\centering
\normalsize
\setlength{\jot}{4pt}\setlength{\tabcolsep}{7pt}
\renewcommand{\arraystretch}{1.12}
\caption{Kirchhoff indices and their network-wide increases after a rank-one update of a single edge $e$.
The edge conductance changes from $1/r_e$ to $\theta/r_e$.
V2/V3 use $g(\theta)=\theta^p$, $p>1$, $0<\theta\le1$;
$\Delta K_{e,v}(\theta)=\widetilde K_v(\theta)-K_v(1)$.}
\label{tab:three-models}
\vspace{4pt}
\begin{tabularx}{\linewidth}{@{}p{0.82in}p{2.28in}X@{}}
\toprule
\textbf{Model} & \textbf{Kirchhoff Index} & \textbf{Kirchhoff Index Increase after Rank-One Update}\\[5pt]
\midrule
\textbf{V1}\newline Vertex-\newline uniform
& $\displaystyle K_1=\tr(L^\dagger)$
& \refstepcounter{equation}\label{eq:V1-expanded}
$\displaystyle\frac{(1-\theta)b_e^\TV(L^\dagger)^2b_e}{r_e-(1-\theta)R_e}
\qquad(\theequation)$\\[15pt]
\textbf{V2}\newline Continuous\newline arclength
& $\displaystyle\begin{aligned}[t]
K_0={}&\tr(L^\dagger H_0)\\[3pt]
&+\frac{\ellv^\TV\rv}{3D}\\[3pt]
&-\frac{\ellv^\TV\diag(\rv)\ellv}{6D^2}
\end{aligned}$
& \refstepcounter{equation}\label{eq:dynamic-V2-explicit}
$\displaystyle\begin{aligned}[t]
&\frac{(1-\theta)b_e^\TV L^\dagger H_2(\theta)L^\dagger b_e}
{r_e-(1-\theta)R_e}\\[3pt]
&+\frac{\ell_e(\theta^p-1)}{D-\ell_e+\ell_e\theta^p}
\left(\boldsymbol e_e-\frac{\ellv}{D}\right)^\TV\\[2pt]
&\quad\cdot\Bigg[U^\TV\dvec(L^\dagger)
+\frac{\rv-\dvec(B^\TV L^\dagger B)}{3}\\[2pt]
&\qquad-\left(\frac{U^\TV L^\dagger U}{2}+\frac{\diag(\rv)}{6}\right)
\left(\frac{a(\theta)}{D-\ell_e+\ell_e\theta^p}+\frac{\ellv}{D}\right)\Bigg]\\[3pt]
&+\frac{(1-\theta)r_e\ell_e\theta^{p-1}[2(D-\ell_e)+\ell_e\theta^p]}
{6(D-\ell_e+\ell_e\theta^p)^2}\qquad(\theequation)
\end{aligned}$\\[15pt]
\textbf{V3}\newline OD-\newline weighted
& $\displaystyle\begin{aligned}[t]
K_\Pi={}&\tr(L^\dagger H_\Pi)\\[3pt]
&+\frac{\rv^\TV(\Pi+\Pi^\TV)\one}{6}\\[3pt]
&-\frac{\rv^\TV\dvec(\Pi)}{6}
\end{aligned}$
& \refstepcounter{equation}\label{eq:dynamic-V3-explicit}
$\displaystyle\begin{aligned}[t]
&\frac{(1-\theta)b_e^\TV L^\dagger H_{\Pi(\theta)}L^\dagger b_e}
{r_e-(1-\theta)R_e}\\[3pt]
&+[z(\theta)-z]^\TV\left[\frac{U^\TV\dvec(L^\dagger)}{2}
+\frac{\rv-\dvec(B^\TV L^\dagger B)}{6}\right]\\[3pt]
&-\tr\!\left\{[\Pi(\theta)-\Pi]^\TV
\left[\frac{U^\TV L^\dagger U}{2}+\frac{\diag(\rv)}{6}\right]\right\}\\[3pt]
&+\frac{(1-\theta)r_e}{6}
\left(\theta^{p-1}z_e-\theta^{2p-1}\Pi_{ee}\right)\qquad(\theequation)
\end{aligned}$\\[8pt]
\bottomrule
\end{tabularx}
\vspace{8pt}
\begin{minipage}{\linewidth}\normalsize
\textit{Inputs.} $a(\theta)=\ellv-\ell_e(1-\theta^p)\boldsymbol e_e$;
$\Pi(\theta)=[\theta^pT_N^{\mathrm{out}}+(1-\theta^p)T_B^{\mathrm{out}}]^\TV
W[\theta^pT_N^{\mathrm{in}}+(1-\theta^p)T_B^{\mathrm{in}}]$;
$z(\theta)=[\Pi(\theta)+\Pi(\theta)^\TV]\one$.
The matrices $H_2(\theta)$ and $H_{\Pi(\theta)}$ are given in
\eqref{eq:H2-theta} and \eqref{eq:H3-dynamic}; the actual OD difference
is expanded in \eqref{eq:OD-change-products}.
\end{minipage}
\end{table}
\clearpage
\begin{table}[p]
\centering
\normalsize
\setlength{\jot}{2pt}\setlength{\tabcolsep}{7pt}
\renewcommand{\arraystretch}{1.08}
\caption{Full Kirchhoff-index changes for deletion and insertion.
Deletion requires a non-bridge road and feasible surviving access;
insertion connects existing vertices. All $L^\dagger$, $R_e$, and $R_f$
refer to the original network.}
\label{tab:add-delete}
\vspace{4pt}
\begin{tabularx}{\linewidth}{@{}p{0.82in}X X@{}}
\toprule
\textbf{Model} & \textbf{Insertion: $K_v(G)-K_v(G+f)$}
& \textbf{Deletion: $K_v(G-e)-K_v(G)$}\\[5pt]
\midrule
\textbf{V1}\newline Vertex-\newline uniform
& \refstepcounter{equation}\label{eq:insert-expanded-1}
$\displaystyle\Delta^+_{f,1}=\frac{b_f^\TV(L^\dagger)^2b_f}{r_f+R_f}
\quad(\theequation)$
& \refstepcounter{equation}\label{eq:delete-expanded-1}
$\displaystyle\Delta^-_{e,1}=\frac{b_e^\TV(L^\dagger)^2b_e}{r_e-R_e}
\quad(\theequation)$\\[10pt]
\midrule
\textbf{V2}\newline Continuous\newline arclength
& \refstepcounter{equation}\label{eq:insert-expanded-2}
$\displaystyle\begin{aligned}[t]
\Delta^+_{f,2}={}&\frac{b_f^\TV L^\dagger H_0^+L^\dagger b_f}{r_f+R_f}\\
&-\frac{\ell_f}{D+\ell_f}
\left(\boldsymbol e_f-\frac{\ellv^+-\ell_f\boldsymbol e_f}{D}\right)^\TV\\
&\quad\cdot\Bigg[(U^+)^\TV\dvec(L^\dagger)
+\frac{\rv^+-\dvec((B^+)^\TV L^\dagger B^+)}{3}\\
&\qquad-\left(\frac{(U^+)^\TV L^\dagger U^+}{2}
+\frac{\diag(\rv^+)}{6}\right)\\
&\qquad\quad\cdot\left(\frac{\ellv^+}{D+\ell_f}
+\frac{\ellv^+-\ell_f\boldsymbol e_f}{D}\right)\Bigg]\quad(\theequation)
\end{aligned}$
& \refstepcounter{equation}\label{eq:delete-expanded-2}
$\displaystyle\begin{aligned}[t]
\Delta^-_{e,2}={}&\frac{b_e^\TV L^\dagger H_0^-L^\dagger b_e}{r_e-R_e}\\
&-\frac{\ell_e}{D-\ell_e}
\left(\boldsymbol e_e-\frac{\ellv}{D}\right)^\TV\\
&\quad\cdot\Bigg[U^\TV\dvec(L^\dagger)
+\frac{\rv-\dvec(B^\TV L^\dagger B)}{3}\\
&\qquad-\left(\frac{U^\TV L^\dagger U}{2}+\frac{\diag(\rv)}{6}\right)\\
&\qquad\quad\cdot\left(\frac{\ellv-\ell_e\boldsymbol e_e}{D-\ell_e}
+\frac{\ellv}{D}\right)\Bigg]\quad(\theequation)
\end{aligned}$\\[10pt]
\midrule
\textbf{V3}\newline OD-\newline weighted
& \refstepcounter{equation}\label{eq:insert-expanded-3}
$\displaystyle\begin{aligned}[t]
\Delta^+_{f,3}={}&\frac{b_f^\TV L^\dagger H_{\Pi^+}L^\dagger b_f}{r_f+R_f}\\
&+\left[\binom{z}{0}-z^+\right]^\TV
\Bigg[\frac{(U^+)^\TV\dvec(L^\dagger)}{2}\\
&\qquad\qquad+\frac{\rv^+-\dvec((B^+)^\TV L^\dagger B^+)}{6}\Bigg]\\
&-\tr\!\Bigg\{\left[\left(\begin{smallmatrix}\Pi&0\\0&0\end{smallmatrix}\right)
-\Pi^+\right]^\TV\\
&\qquad\cdot\left[\frac{(U^+)^\TV L^\dagger U^+}{2}
+\frac{\diag(\rv^+)}{6}\right]\Bigg\}\quad(\theequation)
\end{aligned}$
& \refstepcounter{equation}\label{eq:delete-expanded-3}
$\displaystyle\begin{aligned}[t]
\Delta^-_{e,3}={}&\frac{b_e^\TV L^\dagger H_{\Pi^-}L^\dagger b_e}{r_e-R_e}\\
&+(z^--z)^\TV\Bigg[\frac{U^\TV\dvec(L^\dagger)}{2}\\
&\qquad\qquad+\frac{\rv-\dvec(B^\TV L^\dagger B)}{6}\Bigg]\\
&-\tr\!\Bigg\{(\Pi^--\Pi)^\TV\\
&\qquad\cdot\left[\frac{U^\TV L^\dagger U}{2}
+\frac{\diag(\rv)}{6}\right]\Bigg\}\quad(\theequation)
\end{aligned}$\\[8pt]
\bottomrule
\end{tabularx}
\vspace{7pt}
\begin{minipage}{\linewidth}\normalsize
\textit{Post-edit inputs.}
For deletion, $\Pi^-=(T_B^{\mathrm{out}})^\TV W T_B^{\mathrm{in}}$
has zero row and column $e$, $z^-=(\Pi^-+(\Pi^-)^\TV)\one$, and $H_0^-=H_2(0)$.
For insertion, $B^+=[B\ b_f]$, $U^+=|B^+|$, $\ellv^+=(\ellv^\TV,\ell_f)^\TV$,
$\rv^+=(\rv^\TV,r_f)^\TV$, $\Pi^+=(T_+^{\mathrm{out}})^\TV W T_+^{\mathrm{in}}$,
and $z^+=(\Pi^++(\Pi^+)^\TV)\one$. The block matrix pads $\Pi$ with zeros;
$H_0^+$ and $H_{\Pi^+}$ are defined in \eqref{eq:post-edit-H}.
\end{minipage}
\end{table}
\clearpage
\setlength{\paperwidth}{8.5in}\setlength{\paperheight}{11in}
\pdfpagewidth=\paperwidth\pdfpageheight=\paperheight
\restoregeometry

\section{The Exponent \texorpdfstring{$p$}{p}}\label{sec:access}

The exponent controls how quickly V2 removes sampling mass from a
closing road and how quickly V3 transfers its access probability to
backup roads. A non-bridge road can have an internal cost proportional
to $1/\theta$, even though its endpoints remain connected elsewhere.
Multiplying the retained mass by $\theta^p$ makes this contribution
proportional to $\theta^{p-1}$. For $p>1$ it vanishes.
Under the connectivity and access assumptions in
\Cref{sec:intervention},
\begin{equation}\label{eq:closure-rate}
\big|\widetilde K_v(\theta)-\widetilde K_v(0)\big|
=O(\theta+\theta^p+\theta^{p-1}),\qquad v\in\{2,3\}.
\end{equation}
The $p=1$ rule generally leaves a finite nonzero residual; with
$0<p<1$ and positive initial mass on the road, it can diverge.
The proof, including the limitation for bridge deletion, is given in
\Cref{app:closure}. The rule changes sampling/access probabilities;
it does not assume that physical road length shrinks with $\theta$.

The retention rule also admits a threshold interpretation.
If a minimum acceptable conductance fraction $T$ has distribution
$\operatorname{Beta}(p,1)$, then
\begin{equation}\label{eq:beta-power}
\PP(T\le\theta)=\int_0^\theta p\,t^{p-1}\,dt=\theta^p.
\end{equation}
The threshold distribution is a modeling assumption; its parameters
have not been estimated from the OD data. A general Beta alternative is
\begin{equation}\label{eq:g-beta}
g(\theta)=\frac{1}{\mathrm B(a,b)}
\int_0^\theta t^{a-1}(1-t)^{b-1}\,dt,
\qquad a>1,\ b>0.
\end{equation}
It satisfies $g(\theta)=o(\theta)$; the general bound is
$O(\theta+g(\theta)+g(\theta)/\theta)$. The two tables use the
explicit power-law choice $g(\theta)=\theta^p$ throughout.

Subdivision of a physical road must preserve its sampling measure,
total resistance, and OD weights. Under conditional uniformity,
refinement by the length-fraction matrix $S$ satisfies
\begin{equation}\label{eq:Pi-refinement}
\Pi_{\mathrm{fine}}=S^\TV\Pi_{\mathrm{coarse}}S,
\qquad S_{ea}=\ell_a/\ell_e\ (a\subset e).
\end{equation}
See \Cref{app:subdivision}. All subedges of the same physical road
must receive the same physical intervention.

\section{Spatial Sampling and Road Editing}\label{sec:algorithm}

We construct the electrical graph and its sampling or access distribution
from road polylines, reference resistances, and a fixed area OD matrix.
The resulting current-state objective is used for budgeted greedy road
editing. Each computational subedge retains its physical-road identifier
so that an intervention applies to all segments of the same road.
Projection and subdivision are specified in \Cref{app:implementation};
randomized evaluation is developed in \Cref{sec:randomized-evaluation}.

\subsection{V2: sampling locations on the current road network}
Let $\boldsymbol\theta=(\theta_e)$ contain the current conductance
fractions relative to each road's reference resistance $r_e$.
The current sampling probabilities and electrical model are
\begin{equation}\label{eq:current-v2-law}
\boldsymbol\pi=\frac{\ellv\odot\boldsymbol\theta^{\odot p}}
{\one^\TV(\ellv\odot\boldsymbol\theta^{\odot p})},\qquad
\PP(X\in e)=\pi_e,\qquad
c_e=\frac{\theta_e}{r_e},\qquad p>1.
\end{equation}
Here $\odot$ denotes entrywise multiplication or powers. Conditional on
road $e$, the arclength coordinate is uniform on $[0,\ell_e]$.
Origin and destination are sampled independently from this distribution.
All subedges of one physical road share its $\theta_e$, and their
probabilities add to that road's probability. At the undegraded state,
$\boldsymbol\pi=\ellv/D$. A fully closed road has zero sampling mass;
the denominator must remain positive.

Length and $\theta_e^p$ determine this sampling law. Speed and lane count
can enter the reference resistance, for example through the specified
proxy $r_e=0.06\ell_e/(v_e n_e^{\rm lane})$ when length is in metres and
speed $v_e$ is in kilometres per hour. This proxy is travel time in
minutes divided by effective lane count, not a calibrated congestion
model. At a fixed $\theta_e$, changing $v_e$ or $r_e$ changes the
electrical response but does not introduce an additional factor in
\eqref{eq:current-v2-law}. V2 specifies an evaluation distribution;
it does not specify an observed volume of passengers or vehicles.

\subsection{V3: nearest-road access and diversion}
Each demand area is represented by a fixed interior point $x_i$, or by
a prescribed weighted set of interior points. Distances are evaluated
in a local projected coordinate system with metric units. For an
eligible road with arclength parametrization
$\gamma_e:[0,\ell_e]\to\mathbb R^2$, the projected location is
\begin{equation}\label{eq:nearest-road-projection}
s_{ie}\in\underset{0\le s\le\ell_e}{\operatorname{argmin}}
\|x_i-\gamma_e(s)\|_2,\qquad
 y_{ie}=\gamma_e(s_{ie}),\qquad
 d_{ie}=\|x_i-y_{ie}\|_2.
\end{equation}
Eligible roads are ordered by $d_{ie}$, with identifiers resolving
ties deterministically. The closest road supplies the normal access;
the backup is the closest eligible road with a different physical-road
identifier. Access restrictions, barriers,
and an optional maximum access distance are applied before accepting
candidates. Euclidean proximity alone does not establish legal access.
The geographic point-to-road distance determines the attachment policy;
it is not an effective resistance or an extra edge in the electrical
network. Any off-road access cost requires a separately specified model.

For a single deteriorating normal road with an available backup, the
normal and backup points receive probabilities $\theta^p$ and
$1-\theta^p$, respectively.
Origins and destinations choose conditionally independently. Thus
\eqref{eq:adaptive-v3-data} preserves $W$ while changing attachment
locations. If only the origin is affected, its destination distribution
is unchanged. If both are affected, all four normal/backup combinations
must be included. Repeated interventions reconstruct access probabilities
from the original $W$ and the current road state; previously diverted OD
is not recursively treated as a new source of demand. Multiple degraded
candidates and exhaustion of backups are addressed in
\Cref{app:state-access}.

The road-interval model in \Cref{thm:HPi} uses
$\Pi=(T^{\rm out})^\TV W T^{\rm in}$ and uniform locations conditional
on a road pair. A projected-point implementation instead preserves
$y_{ie}$ exactly. These points are inserted as vertices, and
$P^{\rm out},P^{\rm in}$ denote the resulting area-to-vertex
probability matrices.
With $L_{\rm split}$ the resulting Laplacian, its exact OD metric is
\begin{align}
W_{\rm point}&=(P^{\rm out})^\TV W P^{\rm in},\label{eq:point-joint}\\
K_{\rm point}&=\tr\!\left\{L_{\rm split}^\dagger
\left[\diag\big((W_{\rm point}+W_{\rm point}^\TV)\one\big)
-W_{\rm point}-W_{\rm point}^\TV\right]\right\}.
\label{eq:point-metric}
\end{align}
This is the point-measure version of $K_\nu$ in \Cref{sec:setup}.
It needs no additional road-interior term because the evaluated points
are already vertices. Implementations may instead retain the original
vertices and use $h_x$ with the exact interior kernel in
\eqref{eq:unified-kernel}. These two point representations agree;
uniformly spreading a known projection over its road changes the model.
Neither implementation needs to materialize the dense matrix
$W_{\rm point}$.

\subsection{Graph operations and current-state greedy selection}
The electrical graph contains vertices at true junctions and at
changes in resistance attributes. Within each constant-resistivity
interval, normal, backup, and candidate-connection coordinates are
sorted by arclength. Consecutive coordinates
$s_j<s_{j+1}$ produce a subedge with
\begin{equation}\label{eq:split-resistance-algorithm}
\ell_j=s_{j+1}-s_j,\qquad
r_j=r_e\frac{s_{j+1}-s_j}{\ell_e}.
\end{equation}
A projection coinciding with an existing endpoint reuses its vertex.
Polyline bend points need not be electrical junctions, and a planar
crossing is connected only when the roads have a legal at-grade junction.
Nonzero snapping tolerances introduce a spatial approximation and must
be recorded separately from the exact splitting identity.

A partial reduction changes all subedge conductances of the selected
physical road and updates the sampling/access probabilities; it removes
no geometry. Complete deletion first reassigns its OD endpoints and then
removes all its subedges. An isolated auxiliary vertex is removed only if it no longer supports
demand or a surviving road. Insertion splits the two host
roads at the proposed connection points, adds the new road with positive
resistance and construction cost, and recomputes access candidates that
may have improved. Connectivity, access feasibility, and budget are
checked on the entire proposed state. A deletion that leaves isolated
old access vertices makes the original augmented system singular at
$\theta=0$. Such a trial is evaluated in the compact continuous
representation or on a rebuilt surviving point graph.

At iteration $k$, all responses use the \emph{current} $L_k$ and current
OD law. For one computational edge, set
$\Delta c_e=(\theta_e^{\rm new}-\theta_e^{(k)})/r_e$ and use
\begin{equation}\label{eq:current-rank-one}
L_{k+1}^\dagger=L_k^\dagger-
\frac{\Delta c_e L_k^\dagger b_eb_e^\TV L_k^\dagger}
{1+\Delta c_e b_e^\TV L_k^\dagger b_e}.
\end{equation}
This identity requires the same vertex space and a connected updated
graph. If one physical road contains several computational subedges,
use the grouped update in \Cref{app:cache-updates}. Introducing or
removing vertices requires a common refinement, elimination of
irrelevant vertices, or a new factorization; padding an inverse with
zeros is not valid.

We consider the budgeted design objective
\begin{equation}\label{eq:greedy-objective}
J(G)=\frac{K_{\rm OD}(G)}{K_{\rm OD}(G_0)}
+\lambda\frac{C_{\rm maint}(G)}{C_{\rm maint}(G_0)},\qquad
C_{\rm spent}\le B_{\max}.
\end{equation}
The denominators are fixed positive baseline values, and
$K_{\rm OD}$ is the declared interval or point version throughout.
For geometry-only design, V2 can replace $K_{\rm OD}$.
Deletion importance is a service \emph{loss}; minimizing damage favours
small losses, whereas addition favours large gains. With fixed demand,
a service-only objective generally has no reason to delete useful
conductance. Maintenance savings or a replacement constraint must be
specified when deletions are desired. A decrease of $J$ alone does not
prove that $K_{\rm OD}$ decreased.

Algorithms operate on a road state $G$ containing geometry,
conductance fractions, and access records. In \Cref{alg:road-editing},
$G_k\oplus a$ denotes the trial state obtained by applying physical
action $a$, including every affected subedge and the reconstructed
access maps. The initial reference state has
$\boldsymbol\theta_0=\one$. The proposal routine generates
the finite geometric candidates described in
\Cref{app:implementation}; $C_{\rm build}(a)\ge0$ is the construction
expenditure of the action. \textsc{ScreenAndEvaluate} is specified in
\Cref{alg:random-screening} and returns complete objective values for
its finalists. The pseudoinverse updates denote operations on a linear
solver; they do not require storing a dense inverse. When a trial
changes the vertex set, its graph and grounded factorization are rebuilt.
Only the sampling or access data required by the selected objective
are maintained.

\begin{algorithm}[tbp]
\caption{Greedy road editing with full-score evaluation}
\label{alg:road-editing}
\small
\begin{algorithmic}[1]
\Require $\Gamma_0$, area supports $\{x_i\}$, $W$, $p>1$, $B_{\max}$,
$k_{\max}$, $s$, $q$, $\lambda$, $\varepsilon_J>0$.
\Ensure Final graph $G_k$ and accepted actions $(a_0,\ldots,a_{k-1})$.
\State $G_0\gets\Call{ProjectAndRefine}{\Gamma_0,\{x_i\},\boldsymbol\theta_0,W,p}$
\State $k\gets0$, $C_{\rm spent}\gets0$;
$L_0\gets B_0\diag(\boldsymbol c_0)B_0^\TV$
\While{$k<k_{\max}$}
    \State $\mathcal A_k\gets\{a\in\Call{Propose}{G_k}:\
    C_{\rm spent}+C_{\rm build}(a)\le B_{\max}\}$
    \State $\mathcal F_k,\{J_k^a\}_{a\in\mathcal F_k}
    \gets\Call{ScreenAndEvaluate}{G_k,\mathcal A_k,W,p,s,q,\lambda}$
    \If{$\mathcal F_k=\varnothing$} \State \textbf{break} \EndIf
    \State $a_k\in\underset{a\in\mathcal F_k}{\operatorname{argmin}}\ J_k^a$
    \If{$J(G_k)-J_k^{a_k}\le\varepsilon_J$}
        \State \textbf{break}
    \EndIf
    \State $G_{k+1}\gets G_k\oplus a_k$;
    $C_{\rm spent}\gets C_{\rm spent}+C_{\rm build}(a_k)$
    \State $L_{k+1}\gets B_{k+1}\diag(\boldsymbol c_{k+1})B_{k+1}^\TV$
    \If{$V_{k+1}=V_k$ and $L_{k+1}-L_k=\Delta c_e b_eb_e^\TV$}
        \State $\displaystyle L_{k+1}^\dagger\gets L_k^\dagger-
        \frac{\Delta c_e L_k^\dagger b_eb_e^\TV L_k^\dagger}
        {1+\Delta c_e b_e^\TV L_k^\dagger b_e}$
    \Else
        \State Update by \eqref{eq:grouped-update-algorithm}, or factor the
        rebuilt grounded matrix $(L_{k+1})_g$.
    \EndIf
    \State $\displaystyle \boldsymbol\pi_{k+1}\gets
    \frac{\ellv_{k+1}\odot\boldsymbol\theta_{k+1}^{\odot p}}
    {\one^\TV(\ellv_{k+1}\odot\boldsymbol\theta_{k+1}^{\odot p})}$
    \State $\Pi_{k+1}\gets(T_{k+1}^{\rm out})^\TV W T_{k+1}^{\rm in}$;
    $W_{{\rm point},k+1}\gets(P_{k+1}^{\rm out})^\TV W P_{k+1}^{\rm in}$
    \State $J(G_{k+1})\gets J_k^{a_k}$;
    $k\gets k+1$
\EndWhile
\State \Return $G_k$, $(a_0,\ldots,a_{k-1})$, $K_{\rm OD}(G_k)$, $C_{\rm spent}$.
\end{algorithmic}
\end{algorithm}

\Cref{alg:road-editing} selects the best fully evaluated action among
its screened candidates. The search is restricted to the finite
candidate set, so an accepted improvement need not be the best
intervention over all continuous road locations. The procedure uses
established greedy and randomized techniques
\parencite{PredariEtAl2023,LiZhang2018}.

\section{Randomized Evaluation}\label{sec:randomized-evaluation}

The greedy procedure repeatedly evaluates candidate interventions on
the current network. We use geometric sampling to obtain a finite
candidate set and randomized electrical responses to reduce the cost
of ranking that set. The OD weights remain unchanged during screening.
Each selected candidate is subsequently evaluated using its complete
post-intervention objective before an edit is accepted.

For $N$ deterministic point-OD pairs, let
$A_{\rm OD}=[h_{o_d}-h_{t_d}]_{d=1}^N$ and
$\omega\ge0$ with $\one^\TV\omega=1$. For $s$ independent sign probes,
\begin{equation}\label{eq:sketch}
F=\frac1{\sqrt{s}}A_{\rm OD}\diag(\omega)^{1/2}\Xi,
\qquad Y=L^\dagger F,\qquad
\EE[\|Y^\TV b_e\|_2^2]=
b_e^\TV L^\dagger H L^\dagger b_e,
\end{equation}
where $\Xi\in\{-1,+1\}^{N\times s}$ has independent entries and
$H=A_{\rm OD}\diag(\omega)A_{\rm OD}^\TV$. At explicitly inserted
points, $h_x$ is the corresponding vertex unit vector. Stream OD rows
in blocks when constructing $F$; the full $N\times s$ sign matrix need
not be stored. One grounded sparse factorization and $s$ solves produce
$Y$; any existing-vertex pair then needs only two rows of $Y$.
This follows the random quadratic-form principle
\parencite{AvronToledo2011}; \Cref{app:sketch} proves the identity.

For $N$ sparse OD pairs, the fixed-state shared calculation costs
$O(Ns)$ source accumulation, $s$ sparse solves, and $O(ms)$ to query all
computational edges, with $O(ns)$ response storage. This replaces the
$O(mN)$ OD-query component, not all costs of dynamic editing. An
independent conductance sketch can screen the denominator:
\begin{equation}\label{eq:resistance-sketch-algorithm}
X=\frac1{\sqrt{s}}L^\dagger B\diag(c)^{1/2}\Omega,
\qquad \EE[\|X^\TV b\|_2^2]=b^\TV L^\dagger b,
\end{equation}
where $c$ contains current conductances and $\Omega$ contains independent
edge signs. Compact interior-point queries also require the interior
kernel. A ratio using both estimated numerator and denominator is
generally biased; nearly disconnected candidates need accurate
resistance evaluation rather than denominator clipping.

Adaptive access changes $H$ separately for each tested road. A baseline
shared sketch alone is therefore a screening device, not the complete
adaptive V3 score. Index each physical road to its attached areas and
those areas to their incident OD records. Recompute the affected
endpoint probabilities and their second moments for each finalist,
including normal/backup variance; compute the local interior term
exactly. The detailed moment identity, V2/interval-V3 source construction,
and cache updates appear in \Cref{app:implementation}. Finalists may be
audited by a full OD pass, reducing repeated full passes from all
candidates to a small selected set. Shared screening randomness can be
reused within a fixed state, but validation randomness should be fresh
or the validation should be exact.

The fixed-state quadratic-response estimates are unbiased, whereas a
ratio of estimated quantities need not be. Candidate selection and
successive graph updates also fall outside the fixed-state guarantee.
Evaluating the complete objective before acceptance controls the sign
of each accepted improvement, but provides no global optimality or
greedy approximation guarantee. City-scale running time and changes in
independently measured transportation performance require experiments.

\section{Experiments}\label{sec:experiments}

\subsection{Comparison protocol}

We first use the 22,901-segment high-density Chicago network to trace
the three metric definitions over retained-conductance levels
$\theta\in\{0.5,0.3,0.1,0.05,0.01,0.005,0.001\}$.  V3 uses the complete
set of approximately 3.36 million matched Census OD records.  For every
physical road segment and value of $\theta$, we compute the direct-edge
Kirchhoff increase and convert the scores to percentile ranks.  V1 uses
the discrete vertex objective, V2 uses continuous arclength support with
adaptive sampling mass, and V3 adds projected OD access locations and
backup-access diversion.

We then fix $\theta=0.01$ and repeat the V1--V3 comparison on ten
high-density metropolitan networks: Chicago, Detroit, Los Angeles,
Seattle, San Francisco Bay, Miami, Dallas--Fort Worth, Houston,
Minneapolis--St. Paul, and Atlanta.  A separate seven-city experiment
uses V3-guided edge replacement to examine how the metric translates
from edge ranking to network editing.  We report maps because the
location and continuity of promoted roads matter in addition to a
single rank-correlation coefficient.  The underlying metropolitan
high-density network geometries are separated from the outcome figures
and reported in \Cref{app:network-inputs}.

\subsection{Cross-city agreement and disagreement among V1--V3}

\begin{figure}[p]
  \centering
  \includegraphics[width=\textwidth,height=0.86\textheight,keepaspectratio]
  {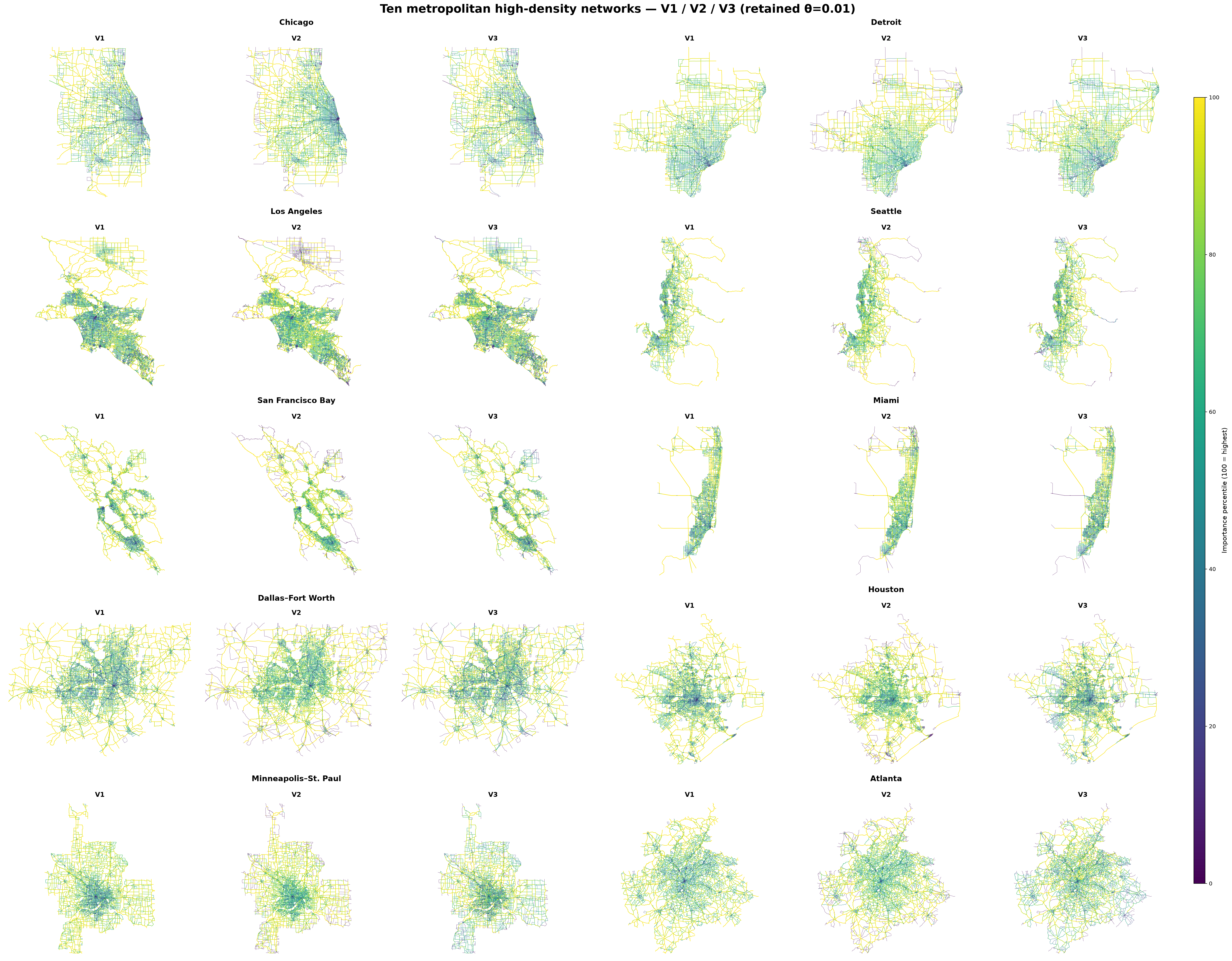}
  \caption{Ten high-density metropolitan road networks at retained
  conductance $\theta=0.01$.  Rows identify cities and columns show V1,
  V2, and V3 percentile ranks on a common 0--100 scale.}
  \label{fig:ten-city-ranks}
\end{figure}

\Cref{fig:ten-city-ranks} shows that all three definitions preserve the
broad network-scale hierarchy: major radial and circumferential
corridors tend to remain highly ranked, and the central street systems
remain visible in every column.  This visual agreement is expected
because all versions share the same network response.  It should not be
interpreted as edge-level equivalence, however, because each panel spans
the full 0--100 percentile range and local rank exchanges are difficult
to see in the raw maps.

\begin{figure}[p]
  \centering
  \includegraphics[width=\textwidth,height=0.86\textheight,keepaspectratio]
  {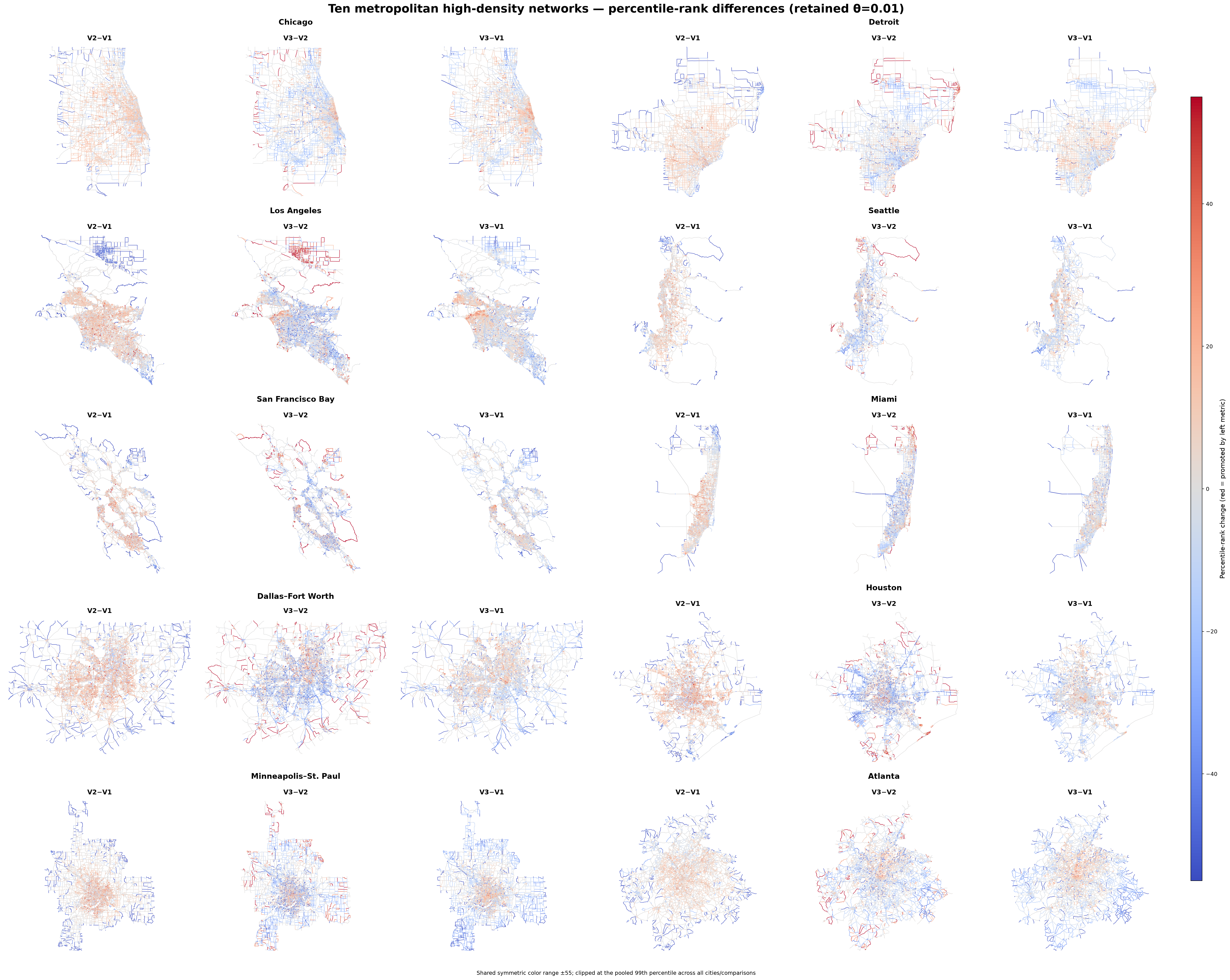}
  \caption{Ten-city signed percentile-rank differences at
  $\theta=0.01$.  Columns show V2$-$V1, V3$-$V2, and V3$-$V1.  The
  symmetric color range is shared by all cities and comparisons and is
  clipped at the pooled 99th percentile for display only.}
  \label{fig:ten-city-differences}
\end{figure}

The signed maps in \Cref{fig:ten-city-differences} expose the changes
hidden by those full-range rankings.  Red denotes promotion by the first
metric named in a subtraction, blue denotes demotion, and near-white
segments move little.  Across all ten cities, V2$-$V1 tends to promote
parts of dense central grids while demoting many long peripheral or
sparsely supported links.  V3$-$V2 is more spatially heterogeneous:
projected OD access and diversion restore selected access roads,
substitute links, and inter-district connectors while downweighting
roads whose V2 importance came mainly from geometric extent.  City form
modulates the pattern--the coastal and constrained networks are more
directional, while Dallas--Fort Worth, Houston, Minneapolis--St. Paul,
and Atlanta distribute changes over broader radial systems--but the
contrast between central promotion and peripheral demotion remains
visible in the net V3$-$V1 column.

The cross-city statistics confirm that the OD step is not a small visual
perturbation.  Averaged over cities, the mean absolute percentile shifts
are 9.40 for V2$-$V1, 11.88 for V3$-$V2, and 8.63 for V3$-$V1.
V3$-$V2 is the largest of the three mean absolute shifts in every city,
ranging from 9.91 points in Detroit to 13.84 in Houston.  The smaller
net V3$-$V1 value is evidence of partial cancellation, not of identical
metrics: the continuous-road correction and the OD-access correction
frequently move the same edge in opposite directions.

\subsection{Chicago mechanism and dependence on retained conductance}

\begin{figure}[p]
  \centering
  \includegraphics[width=\textwidth,height=0.86\textheight,keepaspectratio]
  {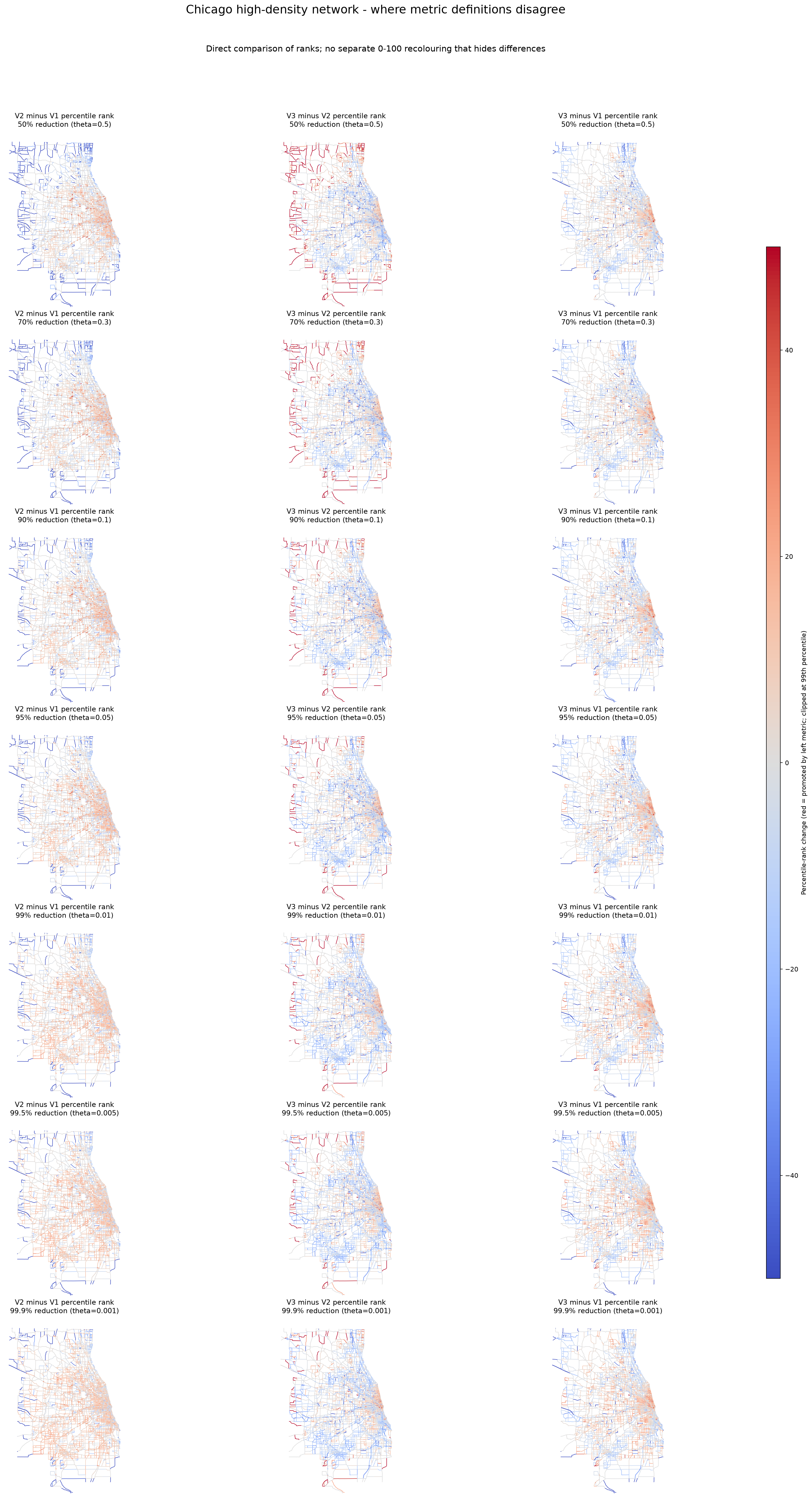}
  \caption{Chicago high-density network: signed percentile-rank changes
  for V2$-$V1, V3$-$V2, and V3$-$V1 across retained-conductance levels.
  Red marks promotion by the first metric in each subtraction and blue
  marks demotion.}
  \label{fig:chicago-high-differences}
\end{figure}

The Chicago high-density panel in \Cref{fig:chicago-high-differences}
shows the same three differences over the complete $\theta$ grid.  All
rows use one common diverging scale, so changes in color intensity can
be compared across retained-conductance levels.  Extreme values are
clipped at the 99th percentile only for display; all statistics below
use the unclipped ranks.

The V2$-$V1 column isolates the move from a fixed discrete-vertex
evaluation set to continuous-road support.  Long, sparse, and peripheral
segments that obtain substantial weight from geometric extent are more
likely to move downward relative to V1, while parts of the central and
denser grid move upward.  A blue segment is therefore less important
\emph{relative to V1}; it is not necessarily unimportant in absolute
terms.  V3$-$V2 adds the nonuniform OD distribution, exact projected
access positions, and backup diversion.  Its peripheral pattern often
reverses V2$-$V1 because an edge demoted by geometric reweighting can
remain an important OD access edge, substitute route, or structural
connector.

The third column is the net comparison because, edge by edge,
\begin{equation}\label{eq:rank-difference-telescope}
 (R_{V3}-R_{V1})=(R_{V2}-R_{V1})+(R_{V3}-R_{V2}).
\end{equation}
The first two fields frequently have opposite signs and therefore
partially cancel in V3$-$V1.  The weaker colors in the third column do
not mean that V3 and V1 are identical.  The residual pattern places more
promotion in central and dense corridors and more demotion on distant
peripheral segments, although neither the North Side nor the South Side
moves uniformly in one direction.

\begin{table}[tbp]
\centering
\caption{Mean absolute edge-percentile differences under the adaptive
metric.  The smaller V3$-$V1 values quantify partial cancellation of the
two successive corrections.}
\label{tab:adaptive-rank-difference-magnitude}
\begin{tabular}{llrrr}
\toprule
Density & $\theta$ & $|V2-V1|$ & $|V3-V2|$ & $|V3-V1|$ \\
\midrule
Low    & 0.5   & 10.6 & 13.7 & 8.8 \\
Low    & 0.001 &  6.6 &  8.5 & 6.8 \\
Medium & 0.5   &  9.9 & 11.9 & 8.7 \\
Medium & 0.001 &  8.3 &  9.2 & 7.9 \\
High   & 0.5   &  9.9 & 11.2 & 9.1 \\
High   & 0.001 &  8.8 & 10.0 & 8.9 \\
\bottomrule
\end{tabular}
\end{table}

At $\theta=0.5$, the Spearman correlations between the V2$-$V1 and
V3$-$V2 difference fields are $-0.701$, $-0.628$, and $-0.553$ in the
low-, medium-, and high-density networks.  Restricting the calculation to
roads more than 10 km from the city center gives $-0.723$, $-0.663$, and
$-0.603$; approximately 76\%, 73\%, and 69--71\% of roads have opposite
signs in the two difference fields.  Thus, the blue periphery in
V2$-$V1 and the red periphery in V3$-$V2 are a systematic negative
association rather than a color-scale artifact.

The complete rankings remain strongly positively associated despite
this anticorrelation of their changes.  In the high-density network at
$\theta=0.5$, the V1--V2, V2--V3, and V1--V3 Spearman correlations are
$0.852$, $0.832$, and $0.894$; at $\theta=0.001$ they are $0.908$,
$0.884$, and $0.900$.  Thus, three rankings can be globally similar while
the incremental changes that connect them are strongly anticorrelated.

Two effects make fewer saturated red and blue segments visible as
$\theta$ approaches zero.  First, every row in a difference-map figure
uses the same color scale, so smaller changes appear nearly white.
Second, the changes actually contract or remain stable.  Under
$g(\theta)=\theta^2$, sampling and access diversion saturate near complete
closure while the network rank-one response shared by V1--V3 becomes
dominant.  The adaptive metric therefore approaches a finite deletion
limit instead of producing progressively larger disagreement among the
three versions.

This behavior differs from the earlier fixed-support formulation.  In
the high-density network at $\theta=0.001$, the previous and adaptive V3
rankings have Spearman correlation $0.458$ and only 13.1\% overlap in
their top 5\%.  The median absolute shift is 22.6 percentile points;
74.4\% of roads move by at least 10 points and 45.1\% move by at least
25 points.  The association between V3 rank and OD endpoint
concentration falls from $0.868$ under fixed support to $0.160$ under
adaptive access.  Thus, similar network-level baseline values do not
imply similar edge-level intervention priorities.

\subsection{From rankings to V3-guided network edits}

\begin{figure}[H]
  \centering
  \includegraphics[width=\textwidth,height=0.86\textheight,keepaspectratio]
  {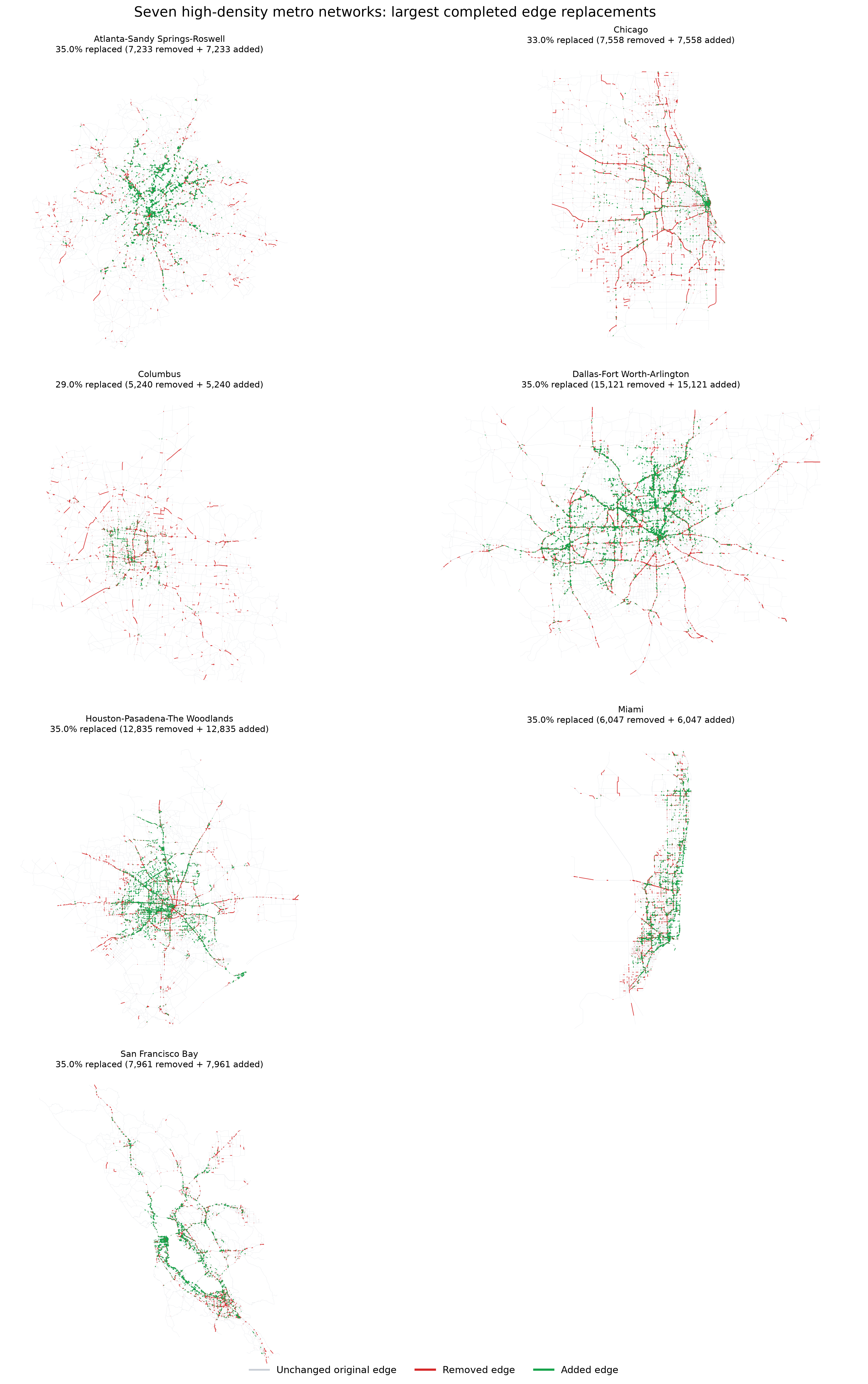}
  \caption{Largest completed V3-guided replacements in seven
  high-density metropolitan networks.  Gray edges are unchanged, red
  edges are removed, and green edges are added.  Each accepted update
  preserves connectivity and pairs equal numbers of additions and
  removals.}
  \label{fig:seven-city-rewiring}
\end{figure}

The separate network-editing experiment in
\Cref{fig:seven-city-rewiring} displays the largest completed
high-density runs.  Columbus replaces 29\% of its original edges,
Chicago 33\%, and the other five cities 35\%; every removal is paired
with an addition, so the edge count is unchanged.  Added edges cluster
most strongly in dense urban cores and around gaps between established
corridors, whereas removals are more widely distributed and often occur
on outer grid or radial segments.  The pattern is adapted to urban
geometry: Miami remains strongly linear, San Francisco Bay follows its
separated subregions and constrained corridors, and the broad Texas
networks show dispersed cross-linking over several centers.

These maps show that V3 produces spatially structured interventions
rather than uniformly scattering edits or simply selecting the longest
roads.  They do not by themselves establish transportation benefit.
The candidate additions still require engineering, land-use, water,
grade, intersection, and construction-cost screening, and the final
networks require independent travel-time, capacity, and flow evaluation.
The ranking comparisons should therefore be read as evidence about the
behavior of the proposed metric, while the edge-replacement maps are a
design experiment rather than a construction recommendation.

\printbibliography[heading=bibintoc,title={References}]

@incollection{BakerFaber2006,
  author    = {Baker, Matthew and Faber, Xander},
  title     = {Metrized Graphs, Laplacian Operators, and Electrical Networks},
  booktitle = {Quantum Graphs and Their Applications},
  editor    = {Berkolaiko, Gregory and Carlson, Robert and Fulling, Stephen A. and Kuchment, Peter},
  series    = {Contemporary Mathematics},
  volume    = {415},
  pages     = {15--33},
  publisher = {American Mathematical Society},
  year      = {2006},
  doi       = {10.1090/conm/415/07857},
  eprint    = {math/0407428},
  eprinttype = {arxiv}
}

@article{KleinRandic1993,
  author  = {Klein, Douglas J. and Randi{\'c}, Milan},
  title   = {Resistance Distance},
  journal = {Journal of Mathematical Chemistry},
  volume  = {12},
  pages   = {81--95},
  year    = {1993},
  doi     = {10.1007/BF01164627}
}

@article{GutmanMohar1996,
  author  = {Gutman, Ivan and Mohar, Bojan},
  title   = {The Quasi-{Wiener} and the {Kirchhoff} Indices Coincide},
  journal = {Journal of Chemical Information and Computer Sciences},
  volume  = {36},
  number  = {5},
  pages   = {982--985},
  year    = {1996},
  doi     = {10.1021/ci960007t}
}

@article{GhoshBoydSaberi2008,
  author  = {Ghosh, Arpita and Boyd, Stephen and Saberi, Amin},
  title   = {Minimizing Effective Resistance of a Graph},
  journal = {SIAM Review},
  volume  = {50},
  number  = {1},
  pages   = {37--66},
  year    = {2008},
  doi     = {10.1137/050645452}
}

@inproceedings{TizghadamLeonGarcia2010,
  author    = {Tizghadam, Ali and Leon-Garcia, Alberto},
  title     = {On Traffic-Aware Betweenness and Network Criticality},
  booktitle = {2010 IEEE Conference on Computer Communications Workshops (INFOCOM Workshops)},
  year      = {2010},
  doi       = {10.1109/INFCOMW.2010.5466694}
}

@inproceedings{HackettEtAl2013,
  author    = {Hackett, Adam and Ajwani, Deepak and Ali, Shoukat and Kirkland, Steve and Morrison, John P.},
  title     = {A Network Configuration Algorithm Based on Optimization of {Kirchhoff} Index},
  booktitle = {2013 IEEE 27th International Symposium on Parallel and Distributed Processing (IPDPS)},
  pages     = {407--417},
  year      = {2013},
  doi       = {10.1109/IPDPS.2013.116}
}

@inproceedings{LiZhang2018,
  author    = {Li, Huan and Zhang, Zhongzhi},
  title     = {{Kirchhoff} Index as a Measure of Edge Centrality in Weighted Networks: Nearly Linear Time Algorithms},
  booktitle = {Proceedings of the Twenty-Ninth Annual ACM-SIAM Symposium on Discrete Algorithms (SODA)},
  pages     = {2377--2396},
  year      = {2018},
  doi       = {10.1137/1.9781611975031.153},
  eprint    = {1708.05959},
  eprinttype = {arxiv}
}

@article{BakerRumely2007,
  author  = {Baker, Matt and Rumely, Robert},
  title   = {Harmonic Analysis on Metrized Graphs},
  journal = {Canadian Journal of Mathematics},
  volume  = {59},
  number  = {2},
  pages   = {225--275},
  year    = {2007},
  doi     = {10.4153/CJM-2007-010-2},
  eprint = {math/0407427},
  eprinttype = {arxiv}
}

@article{Cinkir2011,
  author  = {Çınkır, Zübeyir},
  title   = {The Tau Constant and the Discrete {Laplacian} Matrix of a Metrized Graph},
  journal = {European Journal of Combinatorics},
  volume  = {32},
  number  = {4},
  pages   = {639--655},
  year    = {2011},
  doi     = {10.1016/j.ejc.2011.01.008},
  eprint  = {0902.3401},
  eprinttype = {arxiv}
}

@article{Cinkir2014,
  author  = {Çınkır, Zübeyir},
  title   = {Explicit Computation of Certain {Arakelov--Green} Functions},
  journal = {Kyoto Journal of Mathematics},
  volume  = {54},
  number  = {4},
  pages   = {759--774},
  year    = {2014},
  doi     = {10.1215/21562261-2801804},
  eprint  = {1304.0478},
  eprinttype = {arxiv}
}

@article{AnderesEtAl2020,
  author  = {Anderes, Ethan and M{\o}ller, Jesper and Rasmussen, Jakob G.},
  title   = {Isotropic Covariance Functions on Graphs and Their Edges},
  journal = {The Annals of Statistics},
  volume  = {48},
  number  = {4},
  pages   = {2478--2503},
  year    = {2020},
  doi     = {10.1214/19-AOS1896}
}

@article{deJongShokrieh2022,
  author  = {{de Jong}, Robin and Shokrieh, Farbod},
  title   = {Metric Graphs, Cross Ratios, and {Rayleigh}'s Laws},
  journal = {Rocky Mountain Journal of Mathematics},
  volume  = {52},
  number  = {4},
  pages   = {1403--1422},
  year    = {2022},
  doi     = {10.1216/rmj.2022.52.1403}
}

@article{CianfanelliEtAl2023,
  author  = {Cianfanelli, Leonardo and Como, Giacomo and Ozdaglar, Asuman and Parise, Francesca},
  title   = {Optimal Intervention in Transportation Networks},
  journal = {IEEE Transactions on Automatic Control},
  volume  = {68},
  number  = {12},
  pages   = {7073--7088},
  year    = {2023},
  doi     = {10.1109/TAC.2023.3247542}
}

@article{PredariEtAl2023,
  author  = {Predari, Maria and Berner, Lukas and Kooij, Robert and Meyerhenke, Henning},
  title   = {Greedy Optimization of Resistance-Based Graph Robustness with Global and Local Edge Insertions},
  journal = {Social Network Analysis and Mining},
  volume  = {13},
  eid     = {130},
  year    = {2023},
  doi     = {10.1007/s13278-023-01137-1}
}

@misc{KalmanKrauthgamer2021,
  author  = {Kalman, Lior and Krauthgamer, Robert},
  title   = {Flow Metrics on Graphs},
  year    = {2021},
  eprint  = {2112.06916},
  eprinttype = {arxiv},
  url     = {https://arxiv.org/abs/2112.06916}
}

@article{AvronToledo2011,
  author  = {Avron, Haim and Toledo, Sivan},
  title   = {Randomized Algorithms for Estimating the Trace of an Implicit Symmetric Positive Semi-Definite Matrix},
  journal = {Journal of the ACM},
  volume  = {58},
  number  = {2},
  eid     = {8},
  year    = {2011},
  doi     = {10.1145/1944345.1944349}
}

@inproceedings{MeyerEtAl2021,
  author    = {Meyer, Raphael A. and Musco, Cameron and Musco, Christopher and Woodruff, David P.},
  title     = {{Hutch++}: Optimal Stochastic Trace Estimation},
  booktitle = {Proceedings of the 2021 Symposium on Simplicity in Algorithms (SOSA)},
  pages     = {142--155},
  year      = {2021},
  doi       = {10.1137/1.9781611976496.16}
}

@book{BeckmannEtAl1956,
  author    = {Beckmann, Martin J. and McGuire, C. Bartlett and Winsten, Christopher B.},
  title     = {Studies in the Economics of Transportation},
  publisher = {Yale University Press},
  address   = {New Haven},
  year      = {1956}
}

\appendix
\section{Derivation of the Continuous Position Kernel}\label{app:kernel}

This appendix derives \eqref{eq:kernel-diff} and
\eqref{eq:kernel-same} directly from the Dirichlet energy, making the
connection to standard metric-graph potential theory explicit.

\subsection{Energy orthogonality on every edge}

For an electrical potential $F$ on the metrized graph, let its values
at original vertices be $v\in\RR^n$. On the normalized edge interval
$t\in[0,1]$, decompose
\begin{equation}\label{eq:decomp-F}
F_e(t)=(1-t)v_{u_e}+tv_{v_e}+\psi_e(t),
\qquad \psi_e(0)=\psi_e(1)=0.
\end{equation}
Collect the edge derivatives in $F'(t)=(F'_e(t))$ and
$\psi'(t)=(\psi'_e(t))$. The Dirichlet energy is
\begin{equation}\label{eq:energy-metric}
\mathcal E(F)=\int_0^1F'(t)^\TV\diag(\rv)^{-1}F'(t)\,dt.
\end{equation}
Since $\int_0^1\psi'(t)\,dt=0$, the cross term between the
linear interpolation and $\psi$ vanishes:
\begin{align}
\mathcal E(F)
&=v^\TV B\diag(\rv)^{-1}B^\TV v
+\int_0^1\psi'(t)^\TV\diag(\rv)^{-1}\psi'(t)\,dt\notag\\
&=v^\TV Lv+\int_0^1\psi'(t)^\TV\diag(\rv)^{-1}\psi'(t)\,dt.
\label{eq:orthogonal-energy}
\end{align}
Thus the finite vertex potentials and the zero-boundary interior
fluctuations are orthogonal in energy.

\subsection{The zero-Dirichlet Green kernel}

On one edge $e$, the inverse kernel of the zero-boundary energy is
\begin{equation}\label{eq:green-oneedge}
G_e(t,s)=r_e\big(\min\{t,s\}-ts\big).
\end{equation}
To verify this directly, fix $s\in(0,1)$: the function of $t$ is
piecewise affine, vanishes at $t=0,1$, and its first derivative has
jump $-r_e$ at $t=s$. Consequently,
$-r_e^{-1}\partial_t^2 G_e(t,s)=\delta_s(t)$ under zero-Dirichlet
boundary conditions.

For a linear evaluation functional $F(x)-F(y)$, the squared norm of
that functional with respect to the energy inner product is the
effective resistance. The finite vertex component contributes
\begin{equation}\label{eq:finite-eval-norm}
(h_x-h_y)^\TV L^\dagger(h_x-h_y).
\end{equation}
If $x=x_e(t)$ and $y=x_f(s)$ are on different edges, the interior
fluctuations belong to orthogonal edge spaces. Their squared norms
are $G_e(t,t)=r_e t(1-t)$ and
$G_f(s,s)=r_f s(1-s)$, proving
\eqref{eq:kernel-diff}.

If $x=x_e(t)$ and $y=x_e(s)$ are on the same edge, the interior
functional is their \emph{difference}. Its squared norm is
\begin{align}
&G_e(t,t)+G_e(s,s)-2G_e(t,s)\notag\\
&\quad=r_e\left[t(1-t)+s(1-s)
-2(\min\{t,s\}-ts)\right]\notag\\
&\quad=r_e\left[|t-s|-(t-s)^2\right]
=r_e d(1-d).
\label{eq:same-green-diff}
\end{align}
Furthermore
$h_e(t)-h_e(s)=(s-t)\bv_e$ (up to the arbitrary choice of edge
orientation), so the finite component equals $R_e(t-s)^2$.
This proves \eqref{eq:kernel-same} and the unified
\eqref{eq:unified-kernel}.

\section{From the Double Arclength Integral to \texorpdfstring{$H_0,c_0$}{H0,c0}}\label{app:uniform}

We now carry out every moment and internal-kernel integral needed for
\Cref{thm:H0}.

\subsection{The road-selection probabilities and first moment}

Write $p=\ellv/D$ and let $E_X$ denote the edge containing a random
uniform-arclength location $X$. Then
\begin{equation}
\PP(E_X=e)=p_e,
\qquad T\mid(E_X=e)\sim\operatorname{Unif}[0,1].
\end{equation}
For $e=(u,v)$, the endpoint interpolator is
$h_e(T)=(1-T)\boldsymbol e_u+T\boldsymbol e_v$. Since
$\int_0^1 t\,dt=1/2$,
\begin{equation}\label{eq:E-h-edge}
\int_0^1 h_e(t)dt=\frac12(\boldsymbol e_u+\boldsymbol e_v)
=\frac12 U_{:e}.
\end{equation}
Consequently,
\begin{equation}\label{eq:E-h-X}
\EE[h_X]=\frac12Up=\frac{U\ellv}{2D}=w.
\end{equation}

\subsection{The second moment of endpoint interpolation}

Using
$\int_0^1t^2dt=1/3$,
$\int_0^1(1-t)^2dt=1/3$, and
$\int_0^1t(1-t)dt=1/6$,
\begin{equation}\label{eq:second-edge-expand}
\begin{split}
\int_0^1 h_e(t)h_e(t)^\TV dt={}&
\frac13(\boldsymbol e_u\boldsymbol e_u^\TV+
\boldsymbol e_v\boldsymbol e_v^\TV)\\
&+\frac16(\boldsymbol e_u\boldsymbol e_v^\TV+
\boldsymbol e_v\boldsymbol e_u^\TV).
\end{split}
\end{equation}
Since
$\bv_e\bv_e^\TV=\boldsymbol e_u\boldsymbol e_u^\TV+
\boldsymbol e_v\boldsymbol e_v^\TV
-\boldsymbol e_u\boldsymbol e_v^\TV
-\boldsymbol e_v\boldsymbol e_u^\TV$,
\begin{equation}\label{eq:second-edge-compact}
\int_0^1 h_e(t)h_e(t)^\TV\,dt
=\frac12\diag(U_{:e})-\frac16\bv_e\bv_e^\TV.
\end{equation}
Averaging over edges,
\begin{equation}\label{eq:E-hh-X}
\EE[h_Xh_X^\TV]=
\frac{\diag(U\ellv)}{2D}
-\frac{B\diag(\ellv)B^\TV}{6D}.
\end{equation}

\subsection{The continuous trace component}

Independence and identical distribution of $X,Y$ give
\begin{align}
H_0&=\EE[(h_X-h_Y)(h_X-h_Y)^\TV]\notag\\
&=2\EE[h_Xh_X^\TV]-2\EE[h_X]\EE[h_X]^\TV\notag\\
&=\frac{\diag(U\ellv)}D
-\frac{B\diag(\ellv)B^\TV}{3D}
-\frac{(U\ellv)(U\ellv)^\TV}{2D^2}.
\label{eq:derive-H0}
\end{align}
By linearity of expectation and trace cyclicity,
\begin{align}
&\EE[(h_X-h_Y)^\TV L^\dagger(h_X-h_Y)]\notag\\
&\quad=\EE[\tr(L^\dagger(h_X-h_Y)(h_X-h_Y)^\TV)]
=\tr(L^\dagger H_0).
\label{eq:derive-tr-H0}
\end{align}

\subsection{Within-edge contributions}

If two independent positions lie on \emph{different} edges
$e\ne f$, the expectation in \eqref{eq:kernel-diff} is
\begin{equation}\label{eq:diff-c-mean}
\int_0^1\int_0^1
[r_e t(1-t)+r_f s(1-s)]dt\,ds
=\frac{r_e+r_f}{6}.
\end{equation}
If both positions lie on the \emph{same} edge, using symmetry of the
unit square,
\begin{align}
\EE[|T-S|]&=2\int_0^1\int_0^t(t-s)\,ds\,dt
=\frac13,\label{eq:abs-moment1}\\
\EE[|T-S|^2]&=2\int_0^1\int_0^t(t-s)^2\,ds\,dt
=\frac16.\label{eq:abs-moment2}
\end{align}
It follows that
\begin{equation}\label{eq:same-c-mean}
\EE[C_{\mathrm{in}}\mid E_X=E_Y=e]
=r_e\left(\frac13-\frac16\right)=\frac{r_e}{6}.
\end{equation}
One cannot replace this by $(r_e+r_e)/6=r_e/3$.
The matrix of conditional internal means is
\begin{equation}\label{eq:internal-mean-matrix}
C=\frac16\big[\rv\one^\TV+\one\rv^\TV-\diag(\rv)\big].
\end{equation}
Its diagonal equals $r_e/6$, while its off-diagonal entries equal
$(r_e+r_f)/6$. The law of total expectation therefore yields
\begin{align}
c_0&=p^\TV C p\notag\\
&=\frac16\left[(p^\TV\rv)(\one^\TV p)
+(p^\TV\one)(\rv^\TV p)-p^\TV\diag(\rv)p\right]\notag\\
&=\frac13p^\TV\rv-\frac16p^\TV\diag(\rv)p\notag\\
&=\frac{\ellv^\TV\rv}{3D}
-\frac{\ellv^\TV\diag(\rv)\ellv}{6D^2}.
\label{eq:derive-c0}
\end{align}
Combining \eqref{eq:derive-tr-H0} and \eqref{eq:derive-c0}
proves the identity directly from the double integral
\eqref{eq:K0-integral}.

\subsection{Reduction to a length-weighted vertex index}

From $w=U\ellv/(2D)$,
\begin{equation}\label{eq:rewr-H0}
H_0=2[\diag(w)-ww^\TV]
-\frac{1}{3D}B\diag(\ellv)B^\TV.
\end{equation}
Using the scalar resistance identity \eqref{eq:vertex-R} and
$\one^\TV w=1$, the expected resistance between independent
vertex samples weighted by $w$ is
\begin{equation}\label{eq:weighted-vertex}
\EE_{I,J\sim w}[R_{IJ}]
=2d_L^\TV w-2w^\TV L^\dagger w
=2\tr[L^\dagger(\diag(w)-ww^\TV)].
\end{equation}
Also
\begin{equation}\label{eq:weighted-edgeR}
\tr[L^\dagger B\diag(\ellv)B^\TV]
=\ellv^\TV\dvec(B^\TV L^\dagger B)=\ellv^\TV\rhoE.
\end{equation}
Substituting \eqref{eq:rewr-H0}, \eqref{eq:weighted-vertex},
and \eqref{eq:weighted-edgeR} into
$\tr(L^\dagger H_0)+c_0$ proves
\eqref{eq:K0-vertex-correction}.

\section{Detailed Integration for General OD Matrix \texorpdfstring{$\Pi$}{Pi}}\label{app:odproof}

\subsection{Conditional moments of a road-pair sample}

Let $(E_X,E_Y)=(e,f)$ have probability $\Pi_{ef}$, and
$T,S\stackrel{\mathrm{ind}}\sim\operatorname{Unif}[0,1]$ given
$(e,f)$. The endpoint interpolation has
\begin{equation}\label{eq:mean-cov-edge}
\mu_e=\EE[h_e(T)]=\frac12U_{:e},\qquad
\Cov(h_e(T))=\frac{1}{12}\bv_e\bv_e^\TV.
\end{equation}
Conditional independence gives
\begin{equation}\label{eq:outer-conditional}
\begin{split}
&\EE[(h_e(T)-h_f(S))(h_e(T)-h_f(S))^\TV\mid e,f]\\
&\quad=(\mu_e-\mu_f)(\mu_e-\mu_f)^\TV
+\frac{\bv_e\bv_e^\TV+\bv_f\bv_f^\TV}{12}.
\end{split}
\end{equation}
This formula \emph{also holds for $e=f$} because $T,S$ are
independent draws conditional on a shared edge; the two variance terms
must both be included.

\subsection{Conversion to the finite OD matrix}

Recall $z=(\Pi+\Pi^\TV)\one$. Expanding
\eqref{eq:HPi-outer},
\begin{align}
H_\Pi={}&\frac14U\big[\diag(z)-\Pi-\Pi^\TV\big]U^\TV
+\frac1{12}B\diag(z)B^\TV\notag\\
={}&\frac14U\diag(z)U^\TV
-\frac14 U(\Pi+\Pi^\TV)U^\TV
+\frac1{12}B\diag(z)B^\TV.
\label{eq:HPi-expanding}
\end{align}
For the incidence matrices of non-loop edges,
\begin{equation}\label{eq:uu-identity}
U\diag(z)U^\TV=2\diag(Uz)-B\diag(z)B^\TV.
\end{equation}
Indeed, each weighted edge contributes $z_e$ at its two diagonal
positions; its unsigned and signed off-diagonal contributions cancel.
Substitution yields exactly
\begin{align}
H_\Pi
&=\frac12\diag(Uz)
-\frac14 B\diag(z)B^\TV
-\frac14 U(\Pi+\Pi^\TV)U^\TV
+\frac1{12}B\diag(z)B^\TV\notag\\
&=\frac12\diag(Uz)-\frac14 U(\Pi+\Pi^\TV)U^\TV
-\frac16B\diag(z)B^\TV.
\label{eq:derive-HPi}
\end{align}
Equations \eqref{eq:outer-conditional} and
\eqref{eq:HPi-outer} imply $H_\Pi\succeq0$ even when
$\Pi$ is nonsymmetric: $\diag(z)-\Pi-\Pi^\TV$ is the Laplacian
of the nonnegative symmetric weights $\Pi+\Pi^\TV$, with self-pairs
cancelling on its diagonal, and $B\diag(z)B^\TV\succeq0$.

\subsection{Internal correction with asymmetric OD}

The correction is not affected by OD orientation because the
undirected resistance kernel is symmetric, but the road-pair weights
can be arbitrary. The diagonal correction in
\eqref{eq:internal-mean-matrix} handles equal road-pairs:
\begin{align}
c_\Pi&=\tr(\Pi^\TV C)\notag\\
&=\frac16\tr\!\left[\Pi^\TV(\rv\one^\TV+\one\rv^\TV-\diag(\rv))\right]\notag\\
&=\frac16\big[\rv^\TV\Pi\one+
\rv^\TV\Pi^\TV\one-\rv^\TV\dvec(\Pi)\big]\notag\\
&=\frac16\rv^\TV(z-d_\Pi).
\label{eq:derive-cPi}
\end{align}
Combine \eqref{eq:derive-HPi} and
\eqref{eq:derive-cPi} with \eqref{eq:unified-kernel} to obtain
\Cref{thm:HPi}. The entire calculation is an \emph{exact integration}
for its specified conditional distribution, with no Monte Carlo
approximation.

\subsection{Alternative endpoint-resistance matrix}

For distinct roads $e\ne f$, expand the endpoint part around
$\mu_e,\mu_f$:
\begin{equation}\label{eq:Mdiff-mu}
\begin{split}
M_{ef}:={}&\int_0^1\int_0^1
R_\Gamma(x_e(t),x_f(s))dt\,ds\\
={}&(\mu_e-\mu_f)^\TV L^\dagger(\mu_e-\mu_f)
+\frac{R_e+R_f}{12}+\frac{r_e+r_f}{6}.
\end{split}
\end{equation}
For the equal-weights choice among the two \emph{endpoints} of each
road, the expected finite resistance is
\begin{equation}\label{eq:endpointavg}
E_{ef}^{\mathrm{end}}
=(\mu_e-\mu_f)^\TV L^\dagger(\mu_e-\mu_f)
+\frac{R_e+R_f}{4}.
\end{equation}
Subtracting gives the useful formula
\begin{equation}\label{eq:Mdiff}
M_{ef}=E_{ef}^{\mathrm{end}}
+\frac16[(r_e-R_e)+(r_f-R_f)],\qquad e\ne f.
\end{equation}
For the same edge, use \eqref{eq:kernel-same} directly:
\begin{equation}\label{eq:Msame}
M_{ee}=R_e\EE[(T-S)^2]
+r_e\EE[|T-S|(1-|T-S|)]
=\frac{R_e+r_e}{6}.
\end{equation}
Define the endpoint-average matrix without introducing a separate
vertex-resistance matrix:
\begin{equation}\label{eq:endpoint-matrix}
E^{\mathrm{end}}
=\frac12(U^\TV d_L)\one^\TV
+\frac12\one(d_L^\TV U)
-\frac12U^\TV L^\dagger U.
\end{equation}
Consequently the full road-pair matrix, including its diagonal, is
\begin{equation}\label{eq:M-matrix}
M=E^{\mathrm{end}}+\frac16\big[
(\rv-\rhoE)\one^\TV+\one(\rv-\rhoE)^\TV-\diag(\rv)\big].
\end{equation}
Taking $K_\Pi=\tr(\Pi^\TV M)$ recovers
\eqref{eq:KPi-pair}.

\subsection{V2 as a special case of V3}

For independent uniform-arclength positions,
\begin{equation}\label{eq:special-Pi}
\Pi=\frac{\ellv\ellv^\TV}{D^2},\qquad
z=\frac{2\ellv}{D},\qquad
d_\Pi=\frac{\diag(\ellv)\ellv}{D^2}.
\end{equation}
Insert these quantities into \eqref{eq:HPi}:
\begin{align}
H_\Pi&=\frac{\diag(U\ellv)}{D}
-\frac{(U\ellv)(U\ellv)^\TV}{2D^2}
-\frac{B\diag(\ellv)B^\TV}{3D}=H_0,\\
c_\Pi&=\frac16\rv^\TV\left(\frac{2\ellv}{D}
-\frac{\diag(\ellv)\ellv}{D^2}\right)=c_0.
\end{align}
This proves the strict reduction claimed in \Cref{thm:HPi}.

\section{Single-Edge Perturbation and Its Limits}\label{app:perturb}

\subsection{Rank-one inverse on the zero-mean subspace}

On $\one^\perp$, $L$ is symmetric positive definite. Since
\begin{equation}
L_\theta=L-\frac{1-\theta}{r_e}\bv_e\bv_e^\TV,
\end{equation}
the Sherman--Morrison identity gives
\begin{align}
(L_\theta\!\mid_{\one^\perp})^{-1}
&=(L\mid_{\one^\perp})^{-1}
+\frac{(1-\theta)(L\mid_{\one^\perp})^{-1}
\bv_e\bv_e^\TV(L\mid_{\one^\perp})^{-1}}
{r_e-(1-\theta)\bv_e^\TV L^\dagger\bv_e}.
\end{align}
Extending the inverse by zero on $\operatorname{span}\{\one\}$
proves \eqref{eq:rankone}. The denominator
$r_e-(1-\theta)R_e$ remains positive for $\theta>0$.
At $\theta=0$ it is positive exactly when the edge has an alternative
conducting connection ($R_e<r_e$); this is the non-bridge case.

Taking traces with a fixed $H$,
\begin{align}
\tr[(L_\theta^\dagger-L^\dagger)H]
&=\frac{1-\theta}{r_e-(1-\theta)R_e}
\tr[L^\dagger\bv_e\bv_e^\TV L^\dagger H]\\
&=\frac{1-\theta}{r_e-(1-\theta)R_e}
\bv_e^\TV L^\dagger H L^\dagger\bv_e,
\end{align}
which proves \eqref{eq:fixed-trace-delta}.
For $H=I$, this is the V1 change
\begin{equation}\label{eq:derive-K1theta}
K_1(\theta)-K_1(1)
=\frac{(1-\theta)\bv_e^\TV(L^\dagger)^2\bv_e}
{r_e-(1-\theta)R_e}.
\end{equation}

\subsection{Fixed-support V2 and V3 increments}

\paragraph{Fixed-support reference model.}
For comparison, if V2 and V3 keep the original sampling locations
and OD distribution as the road's resistance changes, their
\emph{earlier fixed-support} scores are
\begin{align}
I_{e,2}^{\mathrm{fix}}(\theta)
&=\frac{(1-\theta)b_e^\TV L^\dagger H_0 L^\dagger b_e}{r_e-(1-\theta)R_e}
+\frac{(1-\theta)\ell_e r_e(2D-\ell_e)}{6\theta D^2},
\label{eq:V2-fixed}\\
I_{e,3}^{\mathrm{fix}}(\theta)
&=\frac{(1-\theta)b_e^\TV L^\dagger H_\Pi L^\dagger b_e}{r_e-(1-\theta)R_e}
+\frac{(1-\theta)r_e(z_e-\Pi_{ee})}{6\theta}.
\label{eq:V3-fixed}
\end{align}
These fixed-support scores are included only as baselines; unlike the
adaptive models in \Cref{tab:three-models}, they can diverge like
$1/\theta$ as an occupied road is closed.

Since physical arclengths remain fixed under the edge's conductance
perturbation, $H_0$ and $H_\Pi$ do not change. The only modified
quantity in their interior corrections is $r_e\mapsto r_e/\theta$.
For V2,
\begin{align}
c_0(\theta)-c_0(1)
&=\left(\frac1\theta-1\right)
\left(\frac{\ell_e r_e}{3D}
-\frac{\ell_e^2r_e}{6D^2}\right)\notag\\
&=\frac{1-\theta}{\theta}
\frac{\ell_e r_e(2D-\ell_e)}{6D^2}.
\label{eq:derive-c2theta}
\end{align}
For V3,
\begin{align}
c_\Pi(\theta)-c_\Pi(1)
&=\left(\frac1\theta-1\right)
\frac{r_e(z_e-\Pi_{ee})}{6}\notag\\
&=\frac{1-\theta}{6\theta}r_e(z_e-\Pi_{ee}).
\label{eq:derive-c3theta}
\end{align}
Adding \eqref{eq:fixed-trace-delta} yields
\eqref{eq:V2-fixed} and \eqref{eq:V3-fixed}. For non-bridge $e$,
$\frac{1-\theta}{r_e-(1-\theta)R_e}$ has a finite limit and the two explicit local terms
are the only possible $1/\theta$ divergences. In particular,
$z-d_\Pi=d_\Pi+(\Pi_{\mathrm{off}}+\Pi_{\mathrm{off}}^\TV)\one$,
where $\Pi_{\mathrm{off}}=\Pi-\diag(d_\Pi)\ge0$.
The $e$th entry is strictly positive whenever the original sampling
distribution has positive probability of touching edge $e$.

\subsection{Expanding changes of the actual road OD}

With the network matrix $L^\dagger$ held fixed, the finite expression
from \Cref{thm:HPi} can be multiplied out without an edge-pair matrix:
\begin{equation}\label{eq:OD-linear-expanded}
\begin{aligned}
\tr(L^\dagger H_\Pi)+\frac{\rv^\TV[z-\dvec(\Pi)]}{6}
={}&z^\TV\left[\frac{U^\TV\dvec(L^\dagger)}{2}
+\frac{\rv-\dvec(B^\TV L^\dagger B)}{6}\right]\\
&-\tr\!\left\{\Pi^\TV
\left[\frac{U^\TV L^\dagger U}{2}+\frac{\diag(\rv)}{6}\right]\right\}.
\end{aligned}
\end{equation}
Indeed, the diagonal part of $H_\Pi$ contributes
$z^\TV U^\TV\dvec(L^\dagger)/2$; symmetry of $U^\TV L^\dagger U$
combines the two OD orientations; and the edge-diagonal terms give
$-z^\TV\dvec(B^\TV L^\dagger B)/6$ and
$-\tr(\Pi^\TV\diag(\rv))/6$.

Apply this identity to two actual joint distributions $\Pi$ and
$\Pi'$ on the same road coordinates. Their marginals are $z$ and $z'$.
The change due solely to their different sampling weights is exactly
\begin{equation}\label{eq:OD-change-expanded}
\begin{aligned}
&(z'-z)^\TV\left[\frac{U^\TV\dvec(L^\dagger)}{2}
+\frac{\rv-\dvec(B^\TV L^\dagger B)}{6}\right]\\
&\hspace{8pt}-\tr\!\left\{(\Pi'-\Pi)^\TV
\left[\frac{U^\TV L^\dagger U}{2}+\frac{\diag(\rv)}{6}\right]\right\}.
\end{aligned}
\end{equation}
The displayed differences compare the two road-pair distributions and their marginals on the same network.

For the adaptive access maps, the joint distribution itself is
\begin{equation}\label{eq:OD-mixture-expanded}
\begin{aligned}
\Pi(\theta)={}&\theta^{2p}(T_N^{\mathrm{out}})^\TV W T_N^{\mathrm{in}}\\
&+\theta^p(1-\theta^p)\left[
(T_N^{\mathrm{out}})^\TV W T_B^{\mathrm{in}}
+(T_B^{\mathrm{out}})^\TV W T_N^{\mathrm{in}}\right]\\
&+(1-\theta^p)^2(T_B^{\mathrm{out}})^\TV W T_B^{\mathrm{in}}.
\end{aligned}
\end{equation}
Subtracting the original joint OD gives the following two-product identity:
\begin{equation}\label{eq:OD-change-products}
\begin{aligned}
\Pi(\theta)-\Pi=(1-\theta^p)\big[&
(T_B^{\mathrm{out}}-T_N^{\mathrm{out}})^\TV W T_\theta^{\mathrm{in}}\\
&+(T_N^{\mathrm{out}})^\TV W
(T_B^{\mathrm{in}}-T_N^{\mathrm{in}})\big].
\end{aligned}
\end{equation}
Because the access matrices are row-stochastic,
\begin{equation}\label{eq:marginal-change-products}
\begin{aligned}
z(\theta)-z=(1-\theta^p)\big[&
(T_B^{\mathrm{out}}-T_N^{\mathrm{out}})^\TV W\one\\
&+(T_B^{\mathrm{in}}-T_N^{\mathrm{in}})^\TV W^\TV\one\big].
\end{aligned}
\end{equation}
This also proves exact conservation of total OD mass.

\subsection{Adaptive arclength weights}

Let $q$ be a road-selection probability vector. Independent origin
and destination selections give $\Pi=qq^\TV$ and $z=2q$.
At a fixed network and fixed edge resistances, the corresponding
continuous index is the following quadratic polynomial in $q$:
\begin{equation}\label{eq:q-functional}
\begin{aligned}
K(q)={}&q^\TV\left[U^\TV\dvec(L^\dagger)
+\frac{\rv-\dvec(B^\TV L^\dagger B)}{3}\right]\\
&-q^\TV\left[\frac{U^\TV L^\dagger U}{2}
+\frac{\diag(\rv)}{6}\right]q.
\end{aligned}
\end{equation}
The matrix in the second line is symmetric. Thus the full difference
for two probability vectors factors as
\begin{equation}\label{eq:q-difference-factored}
\begin{aligned}
K(q')-K(q)=(q'-q)^\TV\Bigg[&U^\TV\dvec(L^\dagger)
+\frac{\rv-\dvec(B^\TV L^\dagger B)}{3}\\
&-\left(\frac{U^\TV L^\dagger U}{2}+\frac{\diag(\rv)}{6}\right)(q'+q)\Bigg].
\end{aligned}
\end{equation}
Here $K(q)$ is the index for the specified physical sampling
probabilities, not a separately defined correction.
For adaptive V2,
\begin{equation}\label{eq:q-theta-difference}
q=\frac{\ellv}{D},\qquad q'=\frac{a(\theta)}{D-\ell_e+\ell_e\theta^p},\qquad
q'-q=\frac{\ell_e(\theta^p-1)}{D-\ell_e+\ell_e\theta^p}
\left(\boldsymbol e_e-\frac{\ellv}{D}\right).
\end{equation}
Substitute these vectors into \eqref{eq:q-difference-factored}.
The additional internal change from $r_e$ to $r_e/\theta$, using
the already updated sampling probability, is
\begin{equation}\label{eq:theta-internal-V2}
\begin{aligned}
&\frac{(1-\theta)r_e}{6\theta}
\left[\frac{2\ell_e\theta^p}{D-\ell_e+\ell_e\theta^p}
-\frac{\ell_e^2\theta^{2p}}{(D-\ell_e+\ell_e\theta^p)^2}\right]\\
&\hspace{15pt}=
\frac{(1-\theta)r_e\ell_e\theta^{p-1}[2(D-\ell_e)+\ell_e\theta^p]}
{6(D-\ell_e+\ell_e\theta^p)^2}.
\end{aligned}
\end{equation}
Finally add the rank-one term in \eqref{eq:fixed-trace-delta},
evaluated at $H_2(\theta)$. This proves the fully expanded
V2 row of \Cref{tab:three-models}.

\subsection{Adaptive OD weights}

Use $\Pi'=\Pi(\theta)$ in \eqref{eq:OD-change-expanded}.
The extra road-interior change caused by the conductance decrease is
\begin{equation}\label{eq:theta-internal-delta}
\frac{(1-\theta)r_e}{6\theta}
[z_e(\theta)-\Pi_{ee}(\theta)]
=\frac{(1-\theta)r_e}{6}
[\theta^{p-1}z_e-\theta^{2p-1}\Pi_{ee}].
\end{equation}
The equality uses the zero column in the backup access maps.
Adding the rank-one response at $H_{\Pi(\theta)}$ yields the
V3 row of \Cref{tab:three-models}. This accounts for the OD redistribution and the change in road-interior resistance.

\subsection{Full deletion and insertion}

For a conductance change $\delta c$ between fixed vertices, the
common vertex-coordinate inverse is
\begin{equation}\label{eq:general-edit-inverse}
L'^\dagger=L^\dagger-
\frac{\delta c\,L^\dagger bb^\TV L^\dagger}{1+\delta c\,b^\TV L^\dagger b}.
\end{equation}
The original and edited networks are required to remain connected.
For a non-bridge deletion, set $\delta c=-1/r_e$. For an insertion,
set $\delta c=1/r_f$. This gives, for fixed $H$,
\begin{align}
\tr(L_{-e}^\dagger H)-\tr(L^\dagger H)
&=\frac{b_e^\TV L^\dagger H L^\dagger b_e}{r_e-R_e},\label{eq:delete-gain}\\
\tr(L^\dagger H)-\tr(L_{+f}^\dagger H)
&=\frac{b_f^\TV L^\dagger H L^\dagger b_f}{r_f+R_f}.\label{eq:insert-gain}
\end{align}
Using $H=I$ proves the V1 row of \Cref{tab:add-delete}.

\paragraph{V2 deletion.}
The two actual probability vectors on the original road coordinates are
\begin{equation}\label{eq:V2-delete-expansion}
q=\frac{\ellv}{D},\qquad
q'=\frac{\ellv-\ell_e\boldsymbol e_e}{D-\ell_e},\qquad
q'-q=-\frac{\ell_e}{D-\ell_e}
\left(\boldsymbol e_e-\frac{\ellv}{D}\right).
\end{equation}
The zero entry at $e$ removes that interval from the sampling support.
Substitution into \eqref{eq:q-difference-factored}, followed by the
rank-one response at $H_0^-$, proves \eqref{eq:delete-expanded-2}.
The same result is obtained by taking $\theta\downarrow0$ in
\eqref{eq:dynamic-V2-explicit}, since its last term tends to zero for $p>1$.

\paragraph{V2 insertion.}
Work with the actual augmented road data from \eqref{eq:augmented-data}.
The old and new probability vectors on these common coordinates are
\begin{equation}\label{eq:V2-insert-expansion}
q=\frac{\ellv^+-\ell_f\boldsymbol e_f}{D},\qquad
q'=\frac{\ellv^+}{D+\ell_f},\qquad
q'-q=\frac{\ell_f}{D+\ell_f}
\left(\boldsymbol e_f-\frac{\ellv^+-\ell_f\boldsymbol e_f}{D}\right).
\end{equation}
With the added coordinate initially zero, \eqref{eq:q-functional}
computed using the original $L^\dagger$ gives exactly the old index.
Use the augmented $U^+,B^+,\rv^+$ in
\eqref{eq:q-difference-factored}; then reverse the sampling-change
sign because insertion gain is old minus new. Adding the positive
rank-one decrease at $H_0^+$ proves \eqref{eq:insert-expanded-2}.
The augmented data in this step specify an algebraic evaluation with
original vertex potentials; the final rank-one update supplies the
actual new network response.

\paragraph{V3 deletion and insertion.}
For deletion, $\Pi^-$ retains the original road coordinates, has
zero row and column $e$, and is built from the feasible backup maps.
Apply \eqref{eq:OD-change-expanded} with $\Pi'=\Pi^-$ and add the
rank-one response at $H_{\Pi^-}$, proving \eqref{eq:delete-expanded-3}.
For insertion, the old joint OD on the augmented coordinates is
$\bigl(\begin{smallmatrix}\Pi&0\\0&0\end{smallmatrix}\bigr)$ and its
marginal is $(z^\TV,0)^\TV$. Use $\Pi^+$ as the actual new joint OD,
reverse the sampling-change sign, and add the insertion response at
$H_{\Pi^+}$. This proves \eqref{eq:insert-expanded-3}.
Preserving all old accesses makes these OD changes zero; admitting
new accesses requires specifying $T_+^{\mathrm{out/in}}$.

\paragraph{Partially activated insertion.}
If the new edge has conductance $\theta/r_f$ instead, and its actual
joint OD is $\Pi^+(\theta)$, the expanded OD-weighted gain is
\begin{equation}\label{eq:partial-insert-gain}
\begin{aligned}
K_\Pi-K_\Pi^+(\theta)={}&
\frac{\theta b_f^\TV L^\dagger H_{\Pi^+(\theta)}L^\dagger b_f}{r_f+\theta R_f}\\
&+\left[\binom{z}{0}-z^+(\theta)\right]^\TV
\left[\frac{(U^+)^\TV\dvec(L^\dagger)}{2}
+\frac{\rv^+-\dvec((B^+)^\TV L^\dagger B^+)}{6}\right]\\
&-\tr\!\left\{\left[
\begin{pmatrix}\Pi&0\\0&0\end{pmatrix}-\Pi^+(\theta)\right]^\TV
\left[\frac{(U^+)^\TV L^\dagger U^+}{2}+\frac{\diag(\rv^+)}{6}\right]\right\}\\
&-\frac{(1-\theta)r_f}{6\theta}
[z_f^+(\theta)-\Pi_{ff}^+(\theta)].
\end{aligned}
\end{equation}
At $\theta=1$, this reduces to the complete-insertion row of
\Cref{tab:add-delete}. A continuous zero-activation limit requires
an insertion access policy whose new-road mass decays sufficiently
fast. The deletion backup rule alone does not determine that policy.
For insertion endpoints inside existing roads, first refine both
comparison states at those positions, preserving the same physical
OD measure. Multiple subedges require a higher-rank update.

\section{Detailed Proof of Closure Consistency}\label{app:closure}

In this proof, $H_v(\theta)$ denotes $H_2(\theta)$ for V2 and $H_{\Pi(\theta)}$ for V3. The function $g$ may be the power law or a Beta CDF specified in \Cref{sec:access}.

\subsection{Control of the network and OD matrices}

Fix a non-bridge edge $e$. Because $L_0$ is positive definite on
$\one^\perp$, $L_\theta^\dagger$ is differentiable at $\theta=0$
in that finite-dimensional subspace. Therefore, for sufficiently small
$\theta>0$, there is a constant $C_L$ such that
\begin{equation}\label{eq:L-rate}
\|L_\theta^\dagger-L_0^\dagger\|
\le C_L\theta,
\qquad \sup_{0\le\theta\le\theta_0}
\|L_\theta^\dagger\|<\infty.
\end{equation}
For adaptive V2, the sampling weights satisfy
$a(\theta)-a(0)=\ell_eg(\theta)\boldsymbol e_e$ and
$Z_\theta-(D-\ell_e)=\ell_eg(\theta)$. If $D-\ell_e>0$,
the rational expression \eqref{eq:H2-theta} is locally Lipschitz
in $a,Z$, so
\begin{equation}\label{eq:H2-rate}
\|H_2(\theta)-H_2(0)\|\le C_Hg(\theta).
\end{equation}
For adaptive V3, each mapping $T_\theta^{\mathrm{out/in}}$ is affine
in $g(\theta)$, and $\Pi(\theta)$ is therefore a quadratic polynomial
in $g(\theta)$ with fixed matrices. Equation \eqref{eq:HPi} is linear
in $\Pi$ and its marginals, giving
\begin{equation}\label{eq:H3-rate}
\|H_{\Pi(\theta)}-H_{\Pi(0)}\|\le C'_Hg(\theta).
\end{equation}
The constants may depend on the fixed graph and raw OD.

\subsection{Control of the interior correction}

For this proof, allow a general $g(\theta)$ with $g(\theta)=o(\theta)$ and use the same sampling/access maps with $\theta^p$ replaced by $g(\theta)$. Write $Z_0=D-\ell_e$ and $a(0)=\ellv-\ell_e\boldsymbol e_e$. The contribution from all surviving
edges in \eqref{eq:adaptive-K2} is a smooth rational function of
$Z_\theta$ near $Z_0>0$, so it differs from its zero-state value by
$O(g(\theta))$. The target-edge contribution satisfies
\begin{equation}\label{eq:c2-bound}
\left|\frac{\ell_e r_e g(\theta)}{3Z_\theta\theta}
-\frac{\ell_e^2r_e g(\theta)^2}{6Z_\theta^2\theta}\right|
\le C_2\frac{g(\theta)}{\theta},
\end{equation}
using $0\le g\le1$. Here $\rv(\theta)=\rv+(\theta^{-1}-1)r_e\boldsymbol e_e$ for $\theta>0$. Thus
\begin{equation}\label{eq:c2rate}
\begin{aligned}
\left|\frac{a(\theta)^\TV\rv(\theta)}{3Z_\theta}
-\frac{a(\theta)^\TV\diag(\rv(\theta))a(\theta)}{6Z_\theta^2}
-\frac{a(0)^\TV\rv}{3Z_0}
+\frac{a(0)^\TV\diag(\rv)a(0)}{6Z_0^2}\right|\\
\le C\,[g(\theta)+g(\theta)/\theta].
\end{aligned}
\end{equation}
For V3, all terms with $j\ne e$ in
\eqref{eq:adaptive-K3} are polynomial in $g(\theta)$ and differ from
the zero-state value by $O(g(\theta))$. The target-edge term is
\begin{equation}\label{eq:c3-edge-expand}
\frac{r_e}{6\theta}
[g(\theta)z_e-g(\theta)^2\Pi_{ee}],
\end{equation}
which is $O(g(\theta)/\theta)$. Therefore
\begin{equation}\label{eq:c3rate}
\begin{aligned}
\left|\frac{\rv(\theta)^\TV[z(\theta)-\dvec(\Pi(\theta))]}{6}
-\frac{(\rv-r_e\boldsymbol e_e)^\TV[z(0)-\dvec(\Pi(0))]}{6}\right|\\
\le C\,[g(\theta)+g(\theta)/\theta].
\end{aligned}
\end{equation}

\subsection{Combining the pieces and the boundary cases}

Use the exact decomposition
\begin{equation}\label{eq:closure-bound-decomp}
\begin{split}
\tr(L_\theta^\dagger H_v(\theta))
-\tr(L_0^\dagger H_v(0))
={}&\tr[(L_\theta^\dagger-L_0^\dagger)H_v(\theta)]\\
&+\tr[L_0^\dagger(H_v(\theta)-H_v(0))].
\end{split}
\end{equation}
For fixed matrix dimension, \eqref{eq:L-rate} and
\eqref{eq:H2-rate} or \eqref{eq:H3-rate} bound these by
$C\theta+C'g(\theta)$. Combining with
\eqref{eq:c2rate} or \eqref{eq:c3rate} yields
the general bound $O(\theta+g(\theta)+g(\theta)/\theta)$,
and \eqref{eq:closure-rate} follows by setting $g(\theta)=\theta^p$.
If $g(\theta)=o(\theta)$, the local contribution vanishes and the
limit is precisely the resistance evaluation over the surviving
network under the specified zero-state sampling law.

If $g(\theta)=\theta$, the V3 target-edge residual in
\eqref{eq:c3-edge-expand} converges to $r_e z_e/6$ (provided
$z_e>0$), and the V2 target-edge term in
\eqref{eq:c2-bound} converges to
$\ell_e r_e/[3(D-\ell_e)]$. Both are generally positive.
For $g(\theta)=\theta^p$ with $0<p<1$ and positive initial target-edge
mass, the first local term diverges like $\theta^{p-1}$.
When $p>1$, the residual vanishes and the displayed rate becomes
$O(\theta^{\min\{1,p-1\}})$. This proves the claimed limit and rate.

\subsection{Bridge deletion}

If $e$ is a bridge, deleting it disconnects $G$. The smallest
positive eigenvalue of $L_\theta$ can tend to zero and
$L_\theta^\dagger$ need not remain bounded on cross-component
injections. Reweighting locations away from the closed edge does not
resolve the infinite resistance between surviving but disconnected
components. One must either forbid the action, record unserved demand,
or model an additional transportation option with explicit costs.
The same issue arises when deleting a multi-edge cut, even if no member
of the cut is individually a bridge.

\section{Subdivision Invariance and the Position-OD Refinement}\label{app:subdivision}

Suppose a physical edge $e$ is a series connection of subintervals
$a\subset e$ of physical lengths $\ell_a$ and resistances
$r_a=(\ell_a/\ell_e)r_e$. On each subinterval the resistance density
is unchanged. The Dirichlet energy
\begin{equation}
\int_e\frac{|F'(s)|^2}{r_e/\ell_e}\,ds
\end{equation}
can be written as the sum of the same integral over the subintervals.
All physical potential functions and evaluation locations are the same
before and after adding auxiliary degree-two vertices. As a result,
$R_\Gamma(x,y)$ and its integral against any fixed physical position
measure $\nu$ are unchanged. This proves invariance of V2 and
precise-location V3 under computational subdivision.

For interval-uniform V3, define
$S_{ea}=\ell_a/\ell_e$ for descendants $a\subset e$ and zero
otherwise. Every coarse-edge row of $S$ sums to one. Conditional on a
coarse origin edge $e$, selecting an independent uniform position
chooses fine edge $a$ with probability $S_{ea}$. The same statement
holds independently for the destination edge. Thus
\begin{equation}
\PP(E_X^{\mathrm{fine}}=a,E_Y^{\mathrm{fine}}=b)
=S_{:a}^\TV\Pi^{\mathrm{coarse}}S_{:b}
=(S^\TV\Pi^{\mathrm{coarse}}S)_{ab},
\end{equation}
which proves \eqref{eq:Pi-refinement}. Within each selected fine edge,
position is again uniform. Therefore the new finite $H_\Pi,c_\Pi$
represent the same physical integral as before.

If a proposed action deactivates the entire physical edge $e$ by the
factor $\theta$, every subedge $a\subset e$ must have conductance
scaled by $\theta$; then the same physical resistance density becomes
$r_e/(\theta\ell_e)$ along that road. A computational operation on
only one subedge has different support and different resistance, so
there is no reason to expect equal intervention scores.

\section{Randomized Response Identity and Examples}\label{app:sketch}

For the matrix sketch in \eqref{eq:sketch}, let
$W_\omega=\diag(\omega)$ and $\Xi\in\{-1,+1\}^{N\times s}$.
Its independent centered entries satisfy
\begin{equation}
\EE[\Xi]=0,\qquad \EE[\Xi\Xi^\TV]=sI_N.
\end{equation}
Consequently,
\begin{align}
\EE[FF^\TV]
&=\frac1s A_{\rm OD}W_\omega^{1/2}
\EE[\Xi\Xi^\TV]W_\omega^{1/2}A_{\rm OD}^\TV\notag\\
&=A_{\rm OD}W_\omega A_{\rm OD}^\TV=H.
\end{align}
Therefore,
\begin{align}
\EE[\|Y^\TV b_e\|_2^2]
&=b_e^\TV L^\dagger\EE[FF^\TV]L^\dagger b_e\notag\\
&=b_e^\TV L^\dagger H L^\dagger b_e.
\end{align}
This derivation proves unbiasedness but not a high-probability
ranking bound.

\paragraph{One unit line segment.}
Take a single road with $\ell=r=1$ and two endpoints. The true
continuum resistance is $R_\Gamma(x(t),x(s))=|t-s|$, so
\begin{equation}
K_0=\int_0^1\int_0^1|t-s|dt\,ds=\frac13.
\end{equation}
Here $L=\bigl(\begin{smallmatrix}1&-1\\-1&1\end{smallmatrix}\bigr)$,
$\tr(L^\dagger)=1/2$,
$\tr(L^\dagger H_0)=1/6$, and $c_0=1/6$.
The example checks both the endpoint and interior contributions.

\paragraph{Three equally sized arms of a tree.}
If $\Gamma$ is a three-armed star with total length one and arms of
length $1/3$, resistance equals path length. Sampling two independent
uniform locations, the same-arm probability is $1/3$, with mean
distance $1/9$; the different-arm probability is $2/3$, with mean
distance $1/3$. Hence
\begin{equation}
K_0=\frac13\cdot\frac19+\frac23\cdot\frac13
=\frac7{27},
\end{equation}
whereas a unit line segment gives $K_0=1/3$. Under the usual
resistance-length convention, both trees have the same metrized-graph
tau constant $1/4$ because the derivative of point-to-point
resistance along a tree has magnitude one almost everywhere.
This illustrates why the tau constant \parencite{Cinkir2011} and the
continuous mean resistance $K_0$ should not be conflated.

\section{Spatial Construction and Randomized Editing Algorithms}\label{app:implementation}

This appendix specifies the construction, updates, and audits used in
\Cref{sec:algorithm,sec:randomized-evaluation}.

\subsection{Projection, independent backups, and electrical splitting}

Maintain a physical-road identifier, an oriented polyline, its actual
arclength, and resistance attributes for each road. An attribute change
splits a road into constant-resistivity calculation intervals without
creating an independent backup road. Define the admissible access set
using road class, access permissions, grade separation, barriers when
available, and an optional access-distance limit. Without such data,
the resulting access model should be described as geometrically
filtered access, not verified real-world entry permission.

For each support point, query a spatial index, compute exact distances
to eligible curves, and retain the two nearest distinct physical-road
identifiers. A bounded search is complete only when its radius is at
least the second returned distance and all intersecting eligible
geometries within that radius have been examined. Increase the radius
or exhaust the index when this condition fails. Equal distances are
resolved by stable identifiers. Project the point to each selected
curve with \eqref{eq:nearest-road-projection}. On a polyline this is the
closest point among its line segments, including segment endpoints.
The normalized coordinate is $t=s_{ie}/\ell_e$ in the \emph{stored}
$u_e$-to-$v_e$ orientation; reversing that orientation changes $t$ to
$1-t$.

\textsc{ProjectAndRefine} in \Cref{alg:geometry} uses the eligible
interval set $E_i^{\rm elig}$ for each area. The function $\operatorname{parent}(e)$ identifies its
physical road. Distance--identifier pairs are minimized
lexicographically, so ties are resolved consistently. The displayed
construction uses exact projected coordinates. If a snapping tolerance
is applied, the coordinates are replaced by the recorded snapped
positions before subdivision. The two access candidates for area $i$
have inserted vertices $v_{i1},v_{i2}$ and current conductance fractions
$\theta_{i1},\theta_{i2}$. Origin and destination maps are constructed
separately when their eligibility rules differ.

\begin{algorithm}[tbp]
\caption{Road projection and electrical graph refinement}
\label{alg:geometry}
\small
\begin{algorithmic}[1]
\Require Metric road curves $\gamma_e$, lengths $\ell_e$, reference resistances
$r_e>0$, physical IDs, supports $x_i$, eligible sets $E_i^{\rm elig}$,
$\boldsymbol\theta$, $W$, $p>1$.
\Ensure Refined graph and point/interval access maps, or \textsc{Infeasible}.
\State $V'\gets V$, $E'\gets E$;
$P^{\rm out/in}\gets0$, $T_{\rm coarse}^{\rm out/in}\gets0$
\For{each area $i$ and $e\in E_i^{\rm elig}$}
    \State $\displaystyle s_{ie}\in\underset{0\le s\le\ell_e}{\operatorname{argmin}}
    \|x_i-\gamma_e(s)\|_2$
    \State $y_{ie}\gets\gamma_e(s_{ie})$;
    $d_{ie}\gets\|x_i-y_{ie}\|_2$
\EndFor
\For{each area $i$}
    \If{$E_i^{\rm elig}=\varnothing$}
        \State \Return \textsc{Infeasible}
    \EndIf
    \State $\displaystyle e_{i1}\in\underset{e\in E_i^{\rm elig}}{\operatorname{argmin}}
    (d_{ie},\operatorname{id}(e))$
    \If{$\{e\in E_i^{\rm elig}:\operatorname{parent}(e)\ne
    \operatorname{parent}(e_{i1})\}=\varnothing$}
        \State \Return \textsc{Infeasible}
    \EndIf
    \State $\displaystyle e_{i2}\in\underset{\substack{e\in E_i^{\rm elig}\\
    \operatorname{parent}(e)\ne\operatorname{parent}(e_{i1})}}
    {\operatorname{argmin}}(d_{ie},\operatorname{id}(e))$
\EndFor
\For{each constant-resistivity interval $e=(u_e,v_e)$}
    \State $(s_0,\ldots,s_t)\gets\operatorname{sortunique}
    (\{0,\ell_e\}\cup\{s_{ie}:e\in\{e_{i1},e_{i2}\}\})$
    \State $v_0\gets u_e$, $v_t\gets v_e$;
    $V'\gets V'\cup\{v_j:1\le j<t\}$, with $x_{v_j}=\gamma_e(s_j)$
    \State $E'\gets(E'\setminus\{e\})\cup
    \{e_j=(v_j,v_{j+1}):0\le j<t\}$
    \For{$j=0,\ldots,t-1$}
        \State $\ell_{e_j}\gets s_{j+1}-s_j$;
        $\displaystyle r_{e_j}\gets r_e\frac{s_{j+1}-s_j}{\ell_e}$
        \State $\operatorname{parent}(e_j)\gets\operatorname{parent}(e)$;
        $c_{e_j}\gets\theta_e/r_{e_j}$
    \EndFor
    \State $v_{ih}\gets v_j$ whenever $e_{ih}=e$ and $s_j=s_{ie}$,
    for $h\in\{1,2\}$.
\EndFor
\For{each area $i$}
    \If{$\theta_{i1}^p+(1-\theta_{i1}^p)\theta_{i2}^p=0$}
        \State \Return \textsc{Infeasible}
    \EndIf
    \State $\displaystyle P^{\rm out/in}_{i,:}\gets
    \frac{\theta_{i1}^p\boldsymbol e_{v_{i1}}^\TV
    +(1-\theta_{i1}^p)\theta_{i2}^p\boldsymbol e_{v_{i2}}^\TV}
    {\theta_{i1}^p+(1-\theta_{i1}^p)\theta_{i2}^p}$
    \State $\displaystyle (T_{\rm coarse}^{\rm out/in})_{i,e_{i1}}\gets
    \frac{\theta_{i1}^p}{\theta_{i1}^p+(1-\theta_{i1}^p)\theta_{i2}^p}$;
    $\displaystyle (T_{\rm coarse}^{\rm out/in})_{i,e_{i2}}\gets
    \frac{(1-\theta_{i1}^p)\theta_{i2}^p}
    {\theta_{i1}^p+(1-\theta_{i1}^p)\theta_{i2}^p}$
\EndFor
\State $L'\gets B'\diag(c')(B')^\TV$;
$W_{\rm point}\gets(P^{\rm out})^\TV W P^{\rm in}$
\State $T_{\rm fine}^{\rm out/in}\gets T_{\rm coarse}^{\rm out/in}S$;
$\Pi_{\rm fine}\gets(T_{\rm fine}^{\rm out})^\TV W T_{\rm fine}^{\rm in}$,
where $S_{ea}=\ell_a/\ell_e$ for $a\subset e$ and $0$ otherwise.
\State \Return $G'=(V',E')$ with $P^{\rm out/in}$,
$T_{\rm fine}^{\rm out/in}$, $W_{\rm point}$, $\Pi_{\rm fine}$, and physical IDs.
\end{algorithmic}
\end{algorithm}

Coincident points on the same connected road location share one vertex;
this does not merge geometrically coincident overpasses. A vertex used
only for a curve bend is a geometry detail. There is no need to insert
an electrical node at every metre. Snapping coordinates a positive
distance apart changes their physical support. Exact subdivision
invariance applies before this approximation, or after fixing and
reporting the snapped support consistently.

For V2, the probability of selecting a subedge is its length times its
parent's $\theta^p$, divided by the current total sampling mass. For
interval V3, use the length-fraction refinement
$\Pi_{\rm fine}=S^\TV\Pi S$. For point V3, attach every OD endpoint to
its actual projected vertex. These rules do not assign equal demand to
newly inserted computational vertices. The vertex-uniform V1 baseline
retains its separate definition and is not subdivision invariant.

\subsection{Access probabilities under successive interventions}\label{app:state-access}

Keep area supports, the original $W$, and a deterministic candidate
selection policy fixed. Re-evaluate available candidates on the current
geometry when a road is removed or inserted. A new road can improve
access for areas near its whole geometry, not just its endpoints.
Deletion affects the candidate lists of areas using the deleted road;
these areas may have OD partners anywhere in the city. The affected-OD
index therefore includes both origins and destinations and does not
truncate the other endpoint by geographic distance.

With two candidates having current fractions $\theta_{i1}$ and
$\theta_{i2}$, a specified priority rule is
\begin{equation}\label{eq:two-current-access}
\PP_i(1)=\frac{\theta_{i1}^p}
{\theta_{i1}^p+(1-\theta_{i1}^p)\theta_{i2}^p},\qquad
\PP_i(2)=\frac{(1-\theta_{i1}^p)\theta_{i2}^p}
{\theta_{i1}^p+(1-\theta_{i1}^p)\theta_{i2}^p}.
\end{equation}
The denominator must be positive. If the backup is healthy
($\theta_{i2}=1$), this reduces exactly to $\theta_{i1}^p$ and
$1-\theta_{i1}^p$, as used in the main single-road model. Further
candidates can be added by assigning each the remaining unassigned
probability times its $\theta^p$, then normalizing the assigned masses.
If every candidate is closed, search for another feasible road or mark
the proposed state infeasible. Silently dropping that area's OD or
renormalizing only the surviving OD pairs changes the problem.
This priority rule is a modeling choice. A finite one-road closure
limit does not guarantee a finite limit when every available route or
access degenerates simultaneously.

For $q$ areas and $n$ inserted vertices,
$P^{\rm out},P^{\rm in}\in\mathbb R_+^{q\times n}$ satisfy
$P^{\rm out}\one=P^{\rm in}\one=\one$; therefore
\begin{equation}
\one^\TV(P^{\rm out})^\TV W P^{\rm in}\one=\one^\TV W\one=1.
\end{equation}
Origin and destination choices are sampled independently conditional
on the area pair. In particular, an OD entry whose two endpoints lie in
the same area does not force their randomly chosen access vertices to
coincide. For any vertex potential $\varphi$, the correct second moment is
\begin{equation}\label{eq:point-second-moment}
\begin{aligned}
\varphi^\TV H_{\rm point}\varphi
={}&(W\one)^\TV P^{\rm out}(\varphi\odot\varphi)
+(W^\TV\one)^\TV P^{\rm in}(\varphi\odot\varphi)\\
&-2(P^{\rm out}\varphi)^\TV W(P^{\rm in}\varphi),
\end{aligned}
\end{equation}
where $H_{\rm point}$ is the bracketed matrix in
\eqref{eq:point-metric}. This follows by expanding the squared
origin--destination potential difference. It includes the variance of
random access. Using only squared differences between mean access
potentials omits that variance. Sparse multiplication by $W$ and the
access maps evaluates this expression without forming $W_{\rm point}$.

The road-interior corrections in the tables apply to interval-uniform
sampling. Exact projected-point queries on the unsplit graph use
$h_x$ and \eqref{eq:unified-kernel}, with the same-edge case treated
explicitly. On a graph containing all evaluated points as vertices,
\eqref{eq:point-metric} already accounts for their full resistance;
adding the interval correction again double counts part of the metric.

\subsection{Geometric proposals and state-dependent greedy decisions}

Generate deletions from current modifiable physical-road IDs. For
additions, sample endpoint roads in proportion to actual arclength and
then sample coordinates uniformly along those roads. This proposal
law is separate from the V2 evaluation law. A declared mixture with
OD-focused proposals may improve candidate coverage but changes only
the searched candidates, not the objective. Retain the random seed and
all proposal probabilities. Reject candidates violating length limits,
construction budget, obstacles, grade/access rules, or prohibited
intersections. Under the simple no-intermediate-junction policy, a new
curve may touch the old network only at its two designated endpoints.
If intermediate at-grade junctions are allowed, each must be inserted
and all affected roads split before scoring the complete action.

The greedy step selects the largest verified reduction
$J(G_k)-J(G_k\oplus a)$ above tolerance. Re-evaluate candidates after
each accepted edit because $L_k$ and the access maps have changed. For multiple
partially degraded roads, use their absolute reference fractions in
\eqref{eq:current-v2-law} and \eqref{eq:two-current-access}; the
conductance increment in \eqref{eq:current-rank-one} is measured
relative to the \emph{current} state. A road already at fraction $0.5$
changed to $0.25$ has a relative reduction factor $0.5$, while its
new sampling/access fraction is based on $0.25^p$.

A deletion first redirects all affected OD to feasible surviving
accesses, removes every descendant subedge, and discards only obsolete
unattached helper vertices. An insertion introduces any required
connection vertices before adding its positive-conductance edge. All
changed parent IDs, positions, subedges, costs, OD rows, and before/after
objective values are recorded. Rejected trials restore the prior state.
For a proposed batch, evaluate the joint post-edit graph. Marginal gains
computed separately on the old graph cannot be added: even two
individually non-bridge roads can form a disconnecting cut when removed
together. Batch acceptance is a separate heuristic, not the same action
sequence as single-edit greedy selection.

\subsection{Random sources for V2 and interval V3}\label{app:random-sources}

The point-OD sketch \eqref{eq:sketch} assumes a fixed finite source
matrix at the state being screened. A mean-only interpolation of
interval locations does not give $H_0$ or $H_\Pi$. Their position
covariance must also be included. The following constructions retain
it without numerical quadrature or dense matrix factorization.

For V2 let $\boldsymbol\pi$ be \eqref{eq:current-v2-law}. An equivalent
matrix representation is
\begin{equation}\label{eq:v2-psd-source}
H_2=\frac12U\big[\diag(\boldsymbol\pi)
-\boldsymbol\pi\boldsymbol\pi^\TV\big]U^\TV
+\frac16B\diag(\boldsymbol\pi)B^\TV.
\end{equation}
This follows from conditional mean $U_{:e}/2$ and conditional covariance
$b_eb_e^\TV/12$ for one uniform point. With independent sign matrices
$\Xi_1,\Xi_2\in\{-1,+1\}^{m\times s}$, define
\begin{equation}\label{eq:v2-random-source}
\begin{aligned}
F_2={}&\frac1{\sqrt{2s}}U
\left[\diag(\boldsymbol\pi)^{1/2}\Xi_1
-\boldsymbol\pi(\boldsymbol\pi^{\odot 1/2})^\TV\Xi_1\right]\\
&+\frac1{\sqrt{6s}}B\diag(\boldsymbol\pi)^{1/2}\Xi_2.
\end{aligned}
\end{equation}
The first covariance is
$U[\diag(\boldsymbol\pi)-\boldsymbol\pi\boldsymbol\pi^\TV]U^\TV/2$;
the second is $B\diag(\boldsymbol\pi)B^\TV/6$, and cross terms vanish.
Thus $\EE[F_2F_2^\TV]=H_2$. The construction uses sparse $B,U$ and
one centering product; it does not materialize the dense rank-one term.

For interval V3, enumerate the $N_\Pi$ nonzero road-pair weights of the
\emph{current} $\Pi$ into $\omega_\Pi$. Let $D_\Pi$ have columns
$(U_{:e}-U_{:f})/2$ for those pairs. With independent signs of compatible
dimensions,
\begin{equation}\label{eq:interval-random-source}
F_\Pi=\frac1{\sqrt{s}}D_\Pi\diag(\omega_\Pi)^{1/2}\Xi_1
+\frac1{\sqrt{12s}}B\diag(z)^{1/2}\Xi_2,
\qquad z=(\Pi+\Pi^\TV)\one.
\end{equation}
The covariance is
$D_\Pi\diag(\omega_\Pi)D_\Pi^\TV+B\diag(z)B^\TV/12=H_\Pi$.
It contains both mean differences and within-road variance, including
same-road OD. For stochastic point access, enumerate its nonzero
origin/destination combinations, or independently sample endpoint
choices for each OD/probe before applying its sign. Both constructions
include the access second moment; merely replacing each endpoint by
its mean does not. Conditional source streaming permits sparse $W$
without an explicit dense road-pair matrix. Compact point and interval
representations still evaluate their specified interior correction.

\subsection{Local diversion correction and candidate audits}\label{app:local-diversion}

For a single target road with a healthy backup and deterministic normal
access, let $A_{\rm OD}$ contain the normal endpoint differences.
Define $\Delta A^{\rm out}$ and $\Delta A^{\rm in}$ columnwise as
backup minus normal endpoint vectors, setting unaffected columns to
zero. For this candidate's potential response $x=L^\dagger b_e$, independent
normal/backup choices imply
\begin{equation}\label{eq:diversion-second-moment}
\begin{aligned}
x^\TV H_{\rm new}x
={}&\left\|\diag(\omega)^{1/2}
\left[A_{\rm OD}+(1-\theta^p)
(\Delta A^{\rm out}-\Delta A^{\rm in})\right]^\TV x\right\|_2^2\\
&+\theta^p(1-\theta^p)
\left(\|\diag(\omega)^{1/2}(\Delta A^{\rm out})^\TV x\|_2^2
+\|\diag(\omega)^{1/2}(\Delta A^{\rm in})^\TV x\|_2^2\right).
\end{aligned}
\end{equation}
Indeed, an OD potential difference equals its normal value plus an
origin Bernoulli displacement minus an independent destination
Bernoulli displacement. Expanding its mean squared value gives the
first line, and adding both conditional variances gives the second.
Use the same OD signs as in the baseline $Y$ to estimate its first line:
\begin{equation}\label{eq:local-shared-signs}
\left\|Y^\TV b_e+
\frac{1-\theta^p}{\sqrt{s}}\Xi^\TV\diag(\omega)^{1/2}
(\Delta A^{\rm out}-\Delta A^{\rm in})^\TV x\right\|_2^2.
\end{equation}
The variance line of \eqref{eq:diversion-second-moment} can be computed
exactly on affected OD columns. Sharing the signs preserves the cross
term with the normal response. Candidate corrections touch only OD
records attached to affected areas, although their other endpoint may
be distant. A high-precision solve for $x$ and a full evaluation of the
sampling/interior change are still required for a reliable finalist
score. This does not promise all adaptive candidates can be fully
scored using only the baseline $Y$.

For more general current access probabilities, use
\eqref{eq:point-second-moment} or the current finite outcome expansion;
the two-choice identity above is not reapplied to accumulated,
already-randomized demand. For V2, changing $\boldsymbol\pi$ alters
sampling globally through its normalization. Its closed-form sampling
change must be evaluated even when only one physical road is modified.

\Cref{alg:random-screening} writes the random source explicitly for
finite point-OD outcomes. Random access outcomes are included with
their joint probabilities in $A_{\rm OD}$ and $\omega$; using only
mean access vectors would omit their variance. V2 and interval V3
use the sources in \eqref{eq:v2-random-source} and
\eqref{eq:interval-random-source}. For a single-edge action $a$, $b_a$ is its incidence column and
$\Delta c_a$ its signed conductance change: $1/r_f$ for insertion,
$-c_e$ for deletion, and $(\theta_e^{\rm new}-\theta_e)/r_e$ for
partial reduction. The score used for initial ranking contains the
fixed-demand electrical response and the maintenance change; the
complete adaptive objective is evaluated for each finalist.
Let $E_{\rm edit}(a)$ contain the computational edges changed by action
$a$. The displayed screening step ranks single-edge actions on a fixed
vertex space. Grouped actions, vertex changes, and singular updates on
the retained coordinates enter $\mathcal R$ for direct full evaluation;
grouped evaluation uses \eqref{eq:grouped-update-algorithm} whenever it
is nonsingular. This fallback can increase the number of full evaluations.
\textsc{Top}$_q$ returns up to $q$ candidates with the largest ranking
scores. The additional subset $\mathcal U$ is sampled uniformly without
replacement and provides exploration outside the top-ranked set.
The trial quantities $\rv^a$ and $\boldsymbol\pi^a$ below are the
current resistances and normalized sampling probabilities on the
surviving trial roads. The exact-score branches use the matrices
already defined in \Cref{sec:setup,sec:algorithm}; no dense
$W_{{\rm point},a}$ or pseudoinverse needs to be formed.

\begin{algorithm}[tbp]
\caption{Randomized screening and exact candidate evaluation}
\label{alg:random-screening}
\small
\begin{algorithmic}[1]
\Require Current $G,L,c,W$, candidates $\mathcal A$, $p>1$, $s$, $q$,
$\lambda$, numerical threshold $\varepsilon_d>0$.
\Ensure Feasible finalists $\mathcal F$ and complete values
$\{J^a\}_{a\in\mathcal F}$.
\State $\Xi_{ij},\Omega_{ij}\overset{\rm iid}{\sim}\operatorname{Unif}\{-1,+1\}$
\State $\displaystyle F\gets\frac1{\sqrt{s}}A_{\rm OD}\diag(\omega)^{1/2}\Xi$
for point OD; use \eqref{eq:v2-random-source} for V2 or
\eqref{eq:interval-random-source} for interval V3.
\State $Y\gets L^\dagger F$;
$\displaystyle X\gets\frac1{\sqrt{s}}L^\dagger B\diag(c)^{1/2}\Omega$
\State $\mathcal R\gets\{a\in\mathcal A:|E_{\rm edit}(a)|\ne1
\text{ or vertex change or singular retained-coordinate update}\}$
\For{each single-edge $a\in\mathcal A\setminus\mathcal R$}
    \If{$1+\Delta c_a\|X^\TV b_a\|_2^2\le\varepsilon_d$}
        \State $\mathcal R\gets\mathcal R\cup\{a\}$
    \Else
        \State $\displaystyle \widehat g_a\gets
        \frac{\Delta c_a\|Y^\TV b_a\|_2^2}
        {[1+\Delta c_a\|X^\TV b_a\|_2^2]K_{\rm OD}(G_0)}
        +\lambda\frac{C_{\rm maint}(G)-C_{\rm maint}(G\oplus a)}
        {C_{\rm maint}(G_0)}$
    \EndIf
\EndFor
\State $\mathcal U\gets\Call{SampleWithoutReplacement}
{\mathcal A\setminus\mathcal R,\min(q,|\mathcal A\setminus\mathcal R|)}$
\State $\mathcal F\gets\operatorname{Top}_q
(\mathcal A\setminus\mathcal R,\widehat g)\cup\mathcal U\cup\mathcal R$
\For{each $a\in\mathcal F$}
    \State $G^a\gets G\oplus a$;
    $L_a\gets B_a^{\rm new}\diag(c_a^{\rm new})(B_a^{\rm new})^\TV$
    \If{$G^a$ is disconnected or its required access is infeasible}
        \State $\mathcal F\gets\mathcal F\setminus\{a\}$;
        \textbf{continue}
    \EndIf
    \State $\rv^a\gets(c_a^{\rm new})^{\odot(-1)}$ on the surviving trial edges.
    \If{$V^a=V$ and $L_a-L=\Delta c_a b_ab_a^\TV$}
        \State $\displaystyle L_a^\dagger\gets L^\dagger-
        \frac{\Delta c_a L^\dagger b_ab_a^\TV L^\dagger}
        {1+\Delta c_a b_a^\TV L^\dagger b_a}$
    \Else
        \State Apply \eqref{eq:grouped-update-algorithm} when valid;
        otherwise factor the rebuilt grounded matrix $(L_a)_g$.
    \EndIf
    \If{V2}
        \State $\displaystyle \boldsymbol\pi^a\gets
        \frac{\ellv^a\odot(\boldsymbol\theta^a)^{\odot p}}
        {\one^\TV[\ellv^a\odot(\boldsymbol\theta^a)^{\odot p}]}$
        \State $\displaystyle K^a\gets\tr(L_a^\dagger H_2^a)
        +\frac{(\boldsymbol\pi^a)^\TV\rv^a}{3}
        -\frac{(\boldsymbol\pi^a)^\TV\diag(\rv^a)\boldsymbol\pi^a}{6}$
    \ElsIf{interval V3}
        \State $\Pi^a\gets(T_a^{\rm out})^\TV W T_a^{\rm in}$;
        $z^a\gets(\Pi^a+(\Pi^a)^\TV)\one$
        \State $\displaystyle K^a\gets\tr(L_a^\dagger H_{\Pi^a})
        +\frac{(\rv^a)^\TV[z^a-\dvec(\Pi^a)]}{6}$
    \Else
        \State $W_{{\rm point},a}\gets(P_a^{\rm out})^\TV W P_a^{\rm in}$
        \State $\displaystyle K^a\gets\tr\!\left\{L_a^\dagger
        \left[\diag((W_{{\rm point},a}+W_{{\rm point},a}^\TV)\one)
        -W_{{\rm point},a}-W_{{\rm point},a}^\TV\right]\right\}$
    \EndIf
    \State $\displaystyle J^a\gets\frac{K^a}{K_{\rm OD}(G_0)}
    +\lambda\frac{C_{\rm maint}(G^a)}{C_{\rm maint}(G_0)}$
\EndFor
\State \Return $\mathcal F$, $\{J^a\}_{a\in\mathcal F}$.
\end{algorithmic}
\end{algorithm}

With a fixed deterministic source factor, a sign estimate for one
numerator has variance at most $2/s$ times the square of its true
value. To see this, write $v=\diag(\omega)^{1/2}A_{\rm OD}^\TV
L^\dagger b_e$; one sign projection has squared value
$(\xi^\TV v)^2$, mean $\|v\|_2^2$, and variance
$2(\|v\|_2^4-\|v\|_4^4)$. Averaging independent probes divides that
variance by $s$. Such a bound concerns a fixed state and candidate,
not the adaptively selected maximum gain. Ratio estimates and differences
of large global metrics can be unstable. Exact audit, or fresh probes
with a valid probabilistic error bound, is required before treating an
apparent small improvement as reliable. If current and trial objective
estimates have absolute error bounds $\varepsilon_{\rm old}$ and
$\varepsilon_{\rm new}$, accept only when the estimated reduction
exceeds their sum plus $\varepsilon_J$.

\subsection{Grouped updates, cache maintenance, and stopping}\label{app:cache-updates}

For a fixed surviving vertex set, ground one vertex and denote the
positive-definite grounded Laplacian by $L_g$. Let $B_{\rm edit}$
contain the grounded incidence columns of the $k$ changed subedges,
and let $\Delta c$ contain their conductance changes. The grouped update is
\begin{equation}\label{eq:grouped-update-algorithm}
\begin{aligned}
(L_g+B_{\rm edit}\diag(\Delta c)B_{\rm edit}^\TV)^{-1}
={}&L_g^{-1}-L_g^{-1}B_{\rm edit}\\
&\!\cdot\left[I_k+\diag(\Delta c)B_{\rm edit}^\TV
L_g^{-1}B_{\rm edit}\right]^{-1}
\diag(\Delta c)B_{\rm edit}^\TV L_g^{-1}.
\end{aligned}
\end{equation}
The small inverse is $k\times k$, and forming
$L_g^{-1}B_{\rm edit}$ requires $k$ sparse solves. Here $k$ counts
changed calculation edges, which may outnumber physical roads.
Connectivity is required on the retained vertex space. If deletion
isolates old access-only vertices, remove them and refactor, or use the
compact continuous representation with its full demand/interior terms;
the inverse on the unreduced graph is singular. For insertion into
road interiors, refine the old graph to include both proposed endpoints
before scoring the new rank-one connection. Handle this dimension change
explicitly. V2 and exact-point V3 preserve their metric under refinement;
a freshly reweighted vertex-uniform V1 does not.

For one accepted fixed-dimension update, with original $Y=L^\dagger F$
and changed source matrix $F+\Delta F$, the correct cache update is
\begin{equation}\label{eq:source-cache-update}
Y_{\rm new}=Y+L^\dagger\Delta F-
\frac{\Delta c_e L^\dagger b_e b_e^\TV
(Y+L^\dagger\Delta F)}{1+\Delta c_e b_e^\TV L^\dagger b_e}.
\end{equation}
This follows by multiplying the rank-one inverse identity by the new
right-hand side. Updating $L$ alone leaves stale sources after OD
reassignment. The electrical sketch source
$B\diag(c)^{1/2}\Omega/\sqrt{s}$ also changes when conductance or
incidence changes. Keep OD/probe sign keys stable while updating a
fixed-dimensional cache; rebuild after incompatible remapping and use
fresh validation randomness. For zero-sum sources, grounded solves
produce the correct potential differences; subtracting the mean recovers
the Moore--Penrose gauge when required.

After each accepted edit, check updated solver residuals, OD mass, and
access feasibility. Refactor when residuals fail or update rank grows.
Stop at the budget/time/edit limit or when no improvement is verified;
independently report the final $K_{\rm OD}$ and costs.

\section{Metropolitan High-Density Road-Network Inputs}\label{app:network-inputs}

This appendix documents the road-network inputs separately from the
metric and intervention results in \Cref{sec:experiments}.  The maps are
constructed from already-built GeoPackages and do not rerun a Kirchhoff
calculation.  Every metropolitan panel uses one OSM source, one
metropolitan boundary, and one road-class and topology rule.  The colors
identify motorway, trunk, primary, secondary, and tertiary roads; gray
links are fixed real-road connectors introduced to preserve the audited
physical topology.  Panel titles report the node and edge counts used in
this network-construction audit.

\begin{figure}[p]
  \centering
  \includegraphics[width=\textwidth,height=0.86\textheight,keepaspectratio]
  {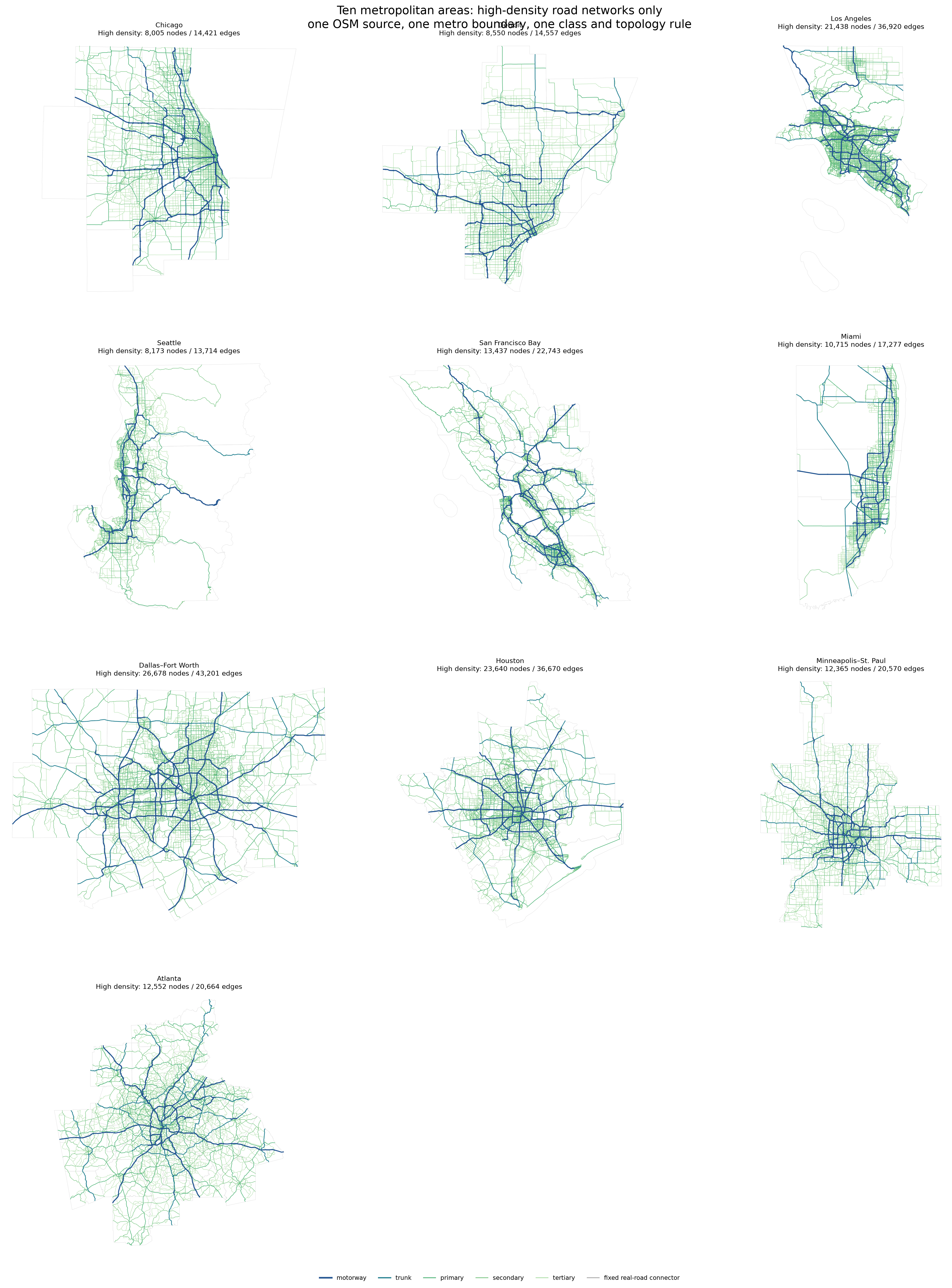}
  \caption{Enlarged high-density road-network inputs for the same ten
  metropolitan areas.  Colors denote OSM road classes and gray denotes
  fixed real-road topology connectors; titles report node and edge
  counts.}
  \label{fig:appendix-high-density-networks}
\end{figure}

The enlarged high-density overview in
\Cref{fig:appendix-high-density-networks} makes the city-specific
morphology easier to inspect.  Chicago and Detroit contain extensive
orthogonal grids; Los Angeles, Dallas--Fort Worth, Houston, and Atlanta
combine dense centers with broad radial systems; Seattle, San Francisco
Bay, and Miami are strongly shaped by water and constrained corridors;
and Minneapolis--St. Paul combines a compact core with long outward
connections.  These structural differences provide context for the
cross-city variation in the signed V1--V3 rank changes.  The figure is
an input audit rather than an importance ranking or intervention result.

\end{document}